\documentclass[reqno,11pt]{amsart}
\usepackage{amssymb}
\usepackage{graphicx}
\usepackage{amsmath}
\usepackage{mathbbol}
\usepackage[margin=1.23in]{geometry}

\usepackage[usenames, dvipsnames]{color}
\usepackage{verbatim}
\usepackage{mathrsfs}
\usepackage{bm}
\usepackage{cite}
\usepackage{color}
\allowdisplaybreaks[4]

\usepackage{subfigure}
\usepackage{pgfplots}
\pgfplotsset{compat=1.18}

\numberwithin{equation}{section}

\newtheorem{theorem}{Theorem}[section]
\newtheorem{corollary}[theorem]{Corollary}
\newtheorem{lemma}[theorem]{Lemma}
\newtheorem{prop}[theorem]{Proposition}

\theoremstyle{definition}
\newtheorem{remark}[theorem]{Remark}

\theoremstyle{definition}

\theoremstyle{definition}

\makeatletter
\def\dashint{\operatorname%
{\,\,\text{\bf-}\kern-.98em\DOTSI\intop\ilimits@}}
\makeatother

\def\\det{\text{\det}}

\def\.5{\frac{1}{2}}

\newcommand{\RN}[1]{%
\textup{\uppercase\expandafter{\romannumeral#1}}%
}

\renewcommand{\epsilon}{\varepsilon}
\newcommand{\nn}{\nonumber}

\newcounter{marnote}

\begin{document}

\title[higher derivative estimates for Navier--Stokes]{Sharp higher-derivative estimates for solutions to the\\ Navier–Stokes equations between nearly touching \\rigid inclusions}

\author[H.G. Li]{Haigang Li$^{*}$}
\address[H.G. Li]{School of Mathematical Sciences, Beijing Normal University, Laboratory of Mathematics and Complex Systems, Ministry of Education, Beijing 100875, China.}
\email{hgli@bnu.edu.cn}
\thanks{$^{*}$Corresponding author.}

\author[P.F. Li]{Pengfei Li}
\address[P.F. Li]{School of Mathematical Sciences, Beijing Normal University, Laboratory of Mathematics and Complex Systems, Ministry of Education, Beijing 100875, China.}
\email{lipf@mail.bnu.edu.cn}

\author[P.H. Zhang]{Peihao Zhang}
\address[P.H. Zhang]
{School of Mathematics and Statistics, Henan University, Kaifeng 475004, Henan, China.}
\email{phzhang@henu.edu.cn}


\date{\today} 



\begin{abstract}
We establish sharp higher-order derivative estimates for the stationary incompressible Navier--Stokes equations in a two-dimensional domain containing two smooth convex rigid inclusions separated by a narrow gap of width $\varepsilon$. In the neck region between the inclusions, the derivatives of order $m+1$ of the velocity and of order $m$ of the pressure blow up at the rate $\varepsilon^{-(m+2)/2}$ at the center of the gap for every $m\ge1$, with the full profile explicit in the local gap width. These rates coincide with the optimal rates of the linear Stokes system; matching lower bounds are obtained under a symmetry assumption on the geometry and for boundary data of sufficiently small amplitude.

The main obstruction is the convective term ${\bf u}\cdot\nabla{\bf u}$, which couples derivatives of different orders and destroys the recursive structure of the existing higher-order Stokes theory. The proof combines three ingredients: a decomposition of the solution in which the singularity is carried by the differences of the rigid-motion coefficients of the two inclusions, whose sharp bounds follow from a Cramer-rule analysis of the resistance matrix; an iterative comparison with Stokes problems carrying the same forcing, closed by two structural conditions on polynomial vector fields that are preserved under the quadratic interaction; and local higher-order estimates on a rescaled neck region, where the convective term becomes an absorbable perturbation of the Stokes operator.
\end{abstract}

\maketitle

\section{Introduction}
Let $D\subset \mathbb{R}^{2}$ be a smooth bounded domain containing two disjoint smooth rigid inclusions $D_1$ and $D_2$. We assume that the inclusions are separated by a small distance and remain a fixed positive distance away from the outer boundary $\partial D$, namely,
\[
\varepsilon:=\operatorname{dist}(D_1,D_2)>0,\quad D_1,D_2\subset D, \quad \operatorname{dist}(D_1\cup D_2,\partial D)>\kappa_0>0,
\]
where $\kappa_0$ is independent of $\varepsilon$. The fluid-structure interaction is governed by the Navier--Stokes system in $\Omega:=D\setminus\overline{D_1\cup D_2}$:
\begin{equation}\label{sto}
	\begin{cases}
\mu\, \Delta{\bf u}=\nabla p+{\bf u}\cdot\nabla{\bf u},\quad\nabla\cdot {\bf u}=0,&\hbox{in}~~\Omega,\\
{\bf u}|_{+}={\bf u}|_{-} &\hbox{on}~~\partial{D_{i}},~i=1,2,\\
{e}({\bf u})=0 &\hbox{in}~~D_{i},~i=1,2,\\
{\bf u}={\boldsymbol\varphi} &\hbox{on}~~\partial{D},
\end{cases}.
\end{equation}
where the constant $\mu>0$ represents the viscosity of the fluid, ${\bf u}$ is the fluid velocity, $p$ is the pressure, the strain tensor ${e}({\bf u}):=\frac{1}{2}(\nabla{\bf u}+(\nabla{\bf u})^{T})$ is defined as the symmetric part of $\nabla{\bf u}$, and the subscript $\pm$ indicates the limit from outside and inside the domain, respectively. Furthermore, we assume that each rigid particle is in equilibrium, implying that the total force and torque on each boundary are zero (see \cite{AKKY}), that is,
\begin{align}\label{sto-2}
 \int_{\partial{D}_{i}} {\boldsymbol\psi}_j\cdot \sigma[{\bf u}, p]\nu=0,\quad i=1,2,~j=1,2,3.
\end{align}
Here $\sigma[{\bf u},p]=2\mu\, {e}({\bf u})-p\,\mathbb{I}$ represents the Cauchy stress tensor and $\mathbb{I}$ is the identity matrix, $\nu$ is the unit outer normal vector of $D_{i}$, and
$$\boldsymbol{\psi}_1 = \boldsymbol{e}_1=\begin{pmatrix}
1 \\
0
\end{pmatrix},\quad \boldsymbol{\psi}_2 = \boldsymbol{e}_2=\begin{pmatrix}
0\\
1
\end{pmatrix}, \quad\boldsymbol{\psi}_3=\begin{pmatrix}
x_{2}\\
-x_{1}
\end{pmatrix}$$
form a basis of the rigid displacements in two dimensions. Since ${e}({\bf u})=0$ in $D_i$, the velocity coincides with a rigid displacement inside each inclusion,
\[
{\bf u}=\sum_{\alpha=1}^{3}C_i^\alpha{\boldsymbol\psi}_\alpha \quad \text{in } D_i,\ i=1,2,
\]
where the coefficients $C_i^\alpha$ are unknowns determined by the equilibrium conditions \eqref{sto-2}. We impose the usual compatibility condition $\int_{\partial D} {\boldsymbol\varphi}\cdot\nu=0$. In this extended formulation, the velocity field ${\bf u}$ is defined on the whole domain $D$ and is constrained to be a rigid motion inside each inclusion, which is equivalent to the usual no-slip transmission condition on $\partial D_i$.

The interaction of viscous flows with rigid inclusions is a classical problem in fluid mechanics, with roots in the works of Stokes \cite{Stokes}, Kirchhoff \cite{Kirchhoff}, and Jeffery \cite{Jeffery}. When neighboring inclusions in a suspension approach distances much smaller than their characteristic size, the intervening narrow gaps generate strongly amplified velocity gradients, pressures, and hydrodynamic stresses; this singular behavior was first elucidated by Reynolds \cite{Reynolds} through lubrication theory. In particular, the amplification of the velocity gradient in the narrow gaps is responsible for the anomalous blow-up of the effective viscosity and the viscous dissipation rate of densely packed suspensions \cite{BGN,BP}. In the steady incompressible setting, the problem is governed by the stationary Navier--Stokes equations \eqref{sto}--\eqref{sto-2}.

An analogous singularity occurs in densely packed composites: the effective conductivity of a medium with nearly touching, perfectly conducting inclusions diverges as the inter-particle distance tends to zero, a phenomenon already quantified in the classical work of Keller \cite{Keller}. The mathematical analysis of field concentration in narrow regions was initiated by Babu\v{s}ka et al. \cite{Bab}, whose numerical experiments on fiber-reinforced composites revealed strong stress concentration in the gaps between nearly touching fibers that cannot be resolved by distance-independent finite element meshes. For elliptic systems with bounded coefficients, the gradient remains uniformly bounded up to contact \cite{BV, LV, LN}. The situation changes dramatically when material parameters degenerate: the gradient may blow up, with rates depending on dimension and geometry. Optimal blow-up rates have been established for scalar conductivity in both the perfect-conductivity \cite{AKL, BLY, BT1, AKL3} and insulated-conductivity \cite{DLY1, LiYang, Ben} regimes, and for linear elasticity with hard inclusions in dimensions two and three \cite{BLL, BLL2}, together with higher-order estimates, asymptotic expansions, and regularity theory \cite{KY, DLTZ, CL21, LLLZ}.

Returning to the fluid problem, the singular behavior is already present in the linear Stokes system, the zero-Reynolds-number limit of \eqref{sto}. Ammari, Kang, Kim, and Yu \cite{AKKY} identified the optimal $\varepsilon^{-1/2}$ blow-up rate for the velocity gradient between two circular cylinders in two dimensions. Li and Xu \cite{LX1, LX2} extended this to general convex inclusions and higher dimensions by adapting the energy-iteration method of \cite{LiBaoYin} to the incompressibility constraint. Refinements include the asymptotic characterization of Li, Zhang, and Zhang \cite{LZZ} and the arbitrary-order derivative theory of Dong, Li, Teng, and Zhang \cite{DLTZ1, DLTZ2,DLTZ3}, who established sharp derivative estimates of all orders in dimensions two and three. Consequently, the singular structure of the linear Stokes system is now understood to arbitrary order.

For the Navier--Stokes system \eqref{sto}--\eqref{sto-2}, by contrast, only the first-order behavior has been known. Li and Zhang \cite{LZ} first extended the linear Stokes analysis to this nonlinear problem, developing a method that absorbs the convective term $\mathbf{u}\cdot\nabla\mathbf{u}$ at the leading singular scale and yields the sharp gradient blow-up rate $\varepsilon^{-1/2}$ in two dimensions. Whether this absorption can be iterated through derivatives of arbitrary order, or whether the convective term generates new singular scales of its own, has remained open. These higher-order estimates govern the fine structure of the singular field and are required for sharp asymptotic expansions and for the convergence analysis of numerical discretizations in narrow geometries, see e.g. \cite{LLLZ}.

To further derive the singularity of the higher-order derivatives, differentiating $\mathbf{u}\cdot\nabla\mathbf{u}$ at order $m$ produces products of derivatives of $\mathbf{u}$ of all intermediate orders, so that an estimate for the $m$-th derivative depends on lower-order information and, through the nonlinear interaction, on the $m$-th derivative itself; the recursive structure of the linear theory \cite{DLTZ1}, in which each auxiliary problem is solved in terms of the previous one, is thereby destroyed. The forcing poses a second difficulty. In the Stokes analysis \cite{DLTZ1}, the right-hand sides of the auxiliary problems belong to explicit polynomial classes and can be treated recursively; in the Navier--Stokes problem, the forcing contains the unknown solution itself, so that this comparison procedure is not closed under the nonlinear interaction. The coupling of derivative orders and the nonlinear evolution of the forcing class are the two obstacles that an arbitrary-order theory must overcome.

In this paper we resolve this problem and develop a systematic arbitrary-order derivative theory for the stationary Navier--Stokes equations. Our main result, Theorem \ref{thm:upper}, establishes sharp estimates for the derivatives of the velocity and pressure of all orders in the narrow gap between two smooth convex rigid inclusions, with blow-up rates that are explicit in the local gap width and coincide with the optimal rates of the linear Stokes problem \cite{DLTZ1}.
To state our results we introduce the geometric notation. After a suitable translation and rotation, the points realizing the minimum distance between $\partial D_1$ and $\partial D_2$ are
\[ P_1=\left(0,\frac{\varepsilon}{2}\right)\in\partial D_1 \quad\text{and}\quad P_2=\left(0,-\frac{\varepsilon}{2}\right)\in\partial D_2, \]
so that $\operatorname{dist}(P_1,P_2) = \varepsilon$. By smoothness, there exists $R>0$, independent of $\varepsilon$, such that the portions of $\partial D_1$ and $\partial D_2$ near the origin are the graphs
\[ x_2=\frac{\varepsilon}{2}+h_1(x_1) \quad\text{and}\quad x_2=-\frac{\varepsilon}{2}-h_2(x_1), \quad |x_1|\le 2R, \]
with $h_1,h_2\in C^\infty((-2R,2R))$ satisfying
\begin{equation}\label{h1h14}
h_1(0)=h_2(0)=0,\quad h_1'(0)=h_2'(0)=0,\quad (h_1+h_2)(x_1)\ge \kappa |x_1|^2 \quad\text{for } |x_1|\le 2R,
\end{equation}
where $\kappa>0$ is independent of $\varepsilon$. Thus the inclusions are relatively convex near the points of closest approach. By smoothness and \eqref{h1h14},
\begin{equation}\label{h1h140}
|h_i(x_1)|\le C|x_1|^2,\quad |h_i'(x_1)|\le C|x_1|,\quad |h_i^{(k)}(x_1)|\le C, \quad k\ge2,\quad i=1,2.
\end{equation}
For $0\le r\le 2R$, the neck region is
\[ \Omega_r := \Big\{ (x_1,x_2)\in\Omega: -\frac{\varepsilon}{2}-h_2(x_1) < x_2 < \frac{\varepsilon}{2}+h_1(x_1), \quad |x_1|<r \Big\}, \]
with upper and lower boundaries
\[ \Gamma_r^+ := \Big\{ x_2=\frac{\varepsilon}{2}+h_1(x_1), \, |x_1|<r \Big\}, \quad \Gamma_r^- := \Big\{ x_2=-\frac{\varepsilon}{2}-h_2(x_1), \, |x_1|<r \Big\}. \]
The local gap width is $\delta(x_1) := \varepsilon+h_1(x_1)+h_2(x_1)$, and \eqref{h1h14}--\eqref{h1h140} imply
\begin{equation}\nn
C^{-1}\big(\varepsilon+|x_1|^2\big) \le \delta(x_1) \le C\big(\varepsilon+|x_1|^2\big).
\end{equation}
Throughout the paper, $C$ denotes a universal positive constant whose value may vary from line to line; unless otherwise stated, it depends only on $\kappa_0$, $\kappa$, $R$, $\boldsymbol{\varphi}$, and appropriate upper bounds for the $C^\infty$-norms of $\partial D_1$ and $\partial D_2$, but is independent of $\varepsilon$.

\begin{theorem}[Upper bounds in 2D]\label{thm:upper}
Assume that \(D_{1}, D_{2}, D, \Omega\) are defined as above. Let \({\bf u} \in H^{1}(D; \mathbb{R}^2) \cap C^{m+1}(\bar{\Omega}; \mathbb{R}^2)\) and \(p \in L^2(D) \cap C^{m}(\bar{\Omega})\) be a solution to \eqref{sto}--\eqref{sto-2}, with \(\boldsymbol{\varphi} \in C^{\infty}(\partial D; \mathbb{R}^2)\), for an integer \(m \geq 0\). Then, for all sufficiently small \(\varepsilon>0\),
\begin{equation}\nn
|\nabla {\bf u}(x)| \leq \frac{C\sqrt{\varepsilon}}{\varepsilon + |x_1|^2}+C, \quad |p(x) - p(z_1, 0)| \leq \frac{C\sqrt{\varepsilon}}{(\varepsilon + |x_1|^2)^{3/2}}+C,\quad
x = (x_1, x_2) \in \Omega_{R},
\end{equation}
for some point \(z = (z_1, 0) \in \Omega_{R}\) with \(|z_1| = R/2\); and, for \(m \geq 1\),
\begin{equation}\nn
|\nabla^{m+1} {\bf u}(x)| + |\nabla^m p(x)| \leq \frac{C\sqrt{\varepsilon}}{(\varepsilon + |x_1|^2)^{\frac{m+3}{2}}}+C, \quad
x = (x_1, x_2) \in \Omega_{R}.
\end{equation}
\end{theorem}

Since the pressure is determined only up to an additive constant, it is measured relative to its value at the reference point $z=(z_1,0)$ with $|z_1|=R/2$, away from the most singular part of the gap.

Theorem \ref{thm:upper} is a priori in nature. The estimates apply to every sufficiently smooth solution of \eqref{sto}--\eqref{sto-2}, independently of any existence or uniqueness theory, and their content is the uniformity in $\varepsilon$. For completeness, we note that the existence of a weak solution follows from energy estimates combined with a Galerkin approximation, while uniqueness holds under an additional smallness condition on the boundary data relative to the viscosity $\mu$; see, e.g., \cite{Lady} and \cite[Chapter~IX]{GaldiBook}. For the corresponding evolution problem, uniqueness of weak solutions in two dimensions was established by Glass and Sueur \cite{GS15}. These arguments adapt in a standard way to the rigid-motion constraint \eqref{sto-2}, and since $\boldsymbol{\varphi}$ and the boundaries $\partial D_i$ are smooth, the classical regularity theory guarantees that any weak solution is smooth up to $\partial\Omega$.

\begin{remark}
Condition \eqref{h1h14} imposes the strict convexity only on the sum $h_1+h_2$ near the origin, while each $h_i$ need not be convex individually; that is, the inclusions are required to be only relatively convex near the points of closest approach, as in \cite{BLY}.
\end{remark}

\begin{remark}[Optimality]
The exponents match those obtained in \cite[Theorem~1.1]{DLTZ1} for the Stokes system: the convective nonlinearity does not worsen the singular behavior of the higher derivatives in the narrow gap. Matching lower bounds are established in Section \ref{sec:5}: under a symmetry assumption on the geometry and for boundary data of sufficiently small amplitude, the Navier--Stokes solution is a quadratic perturbation of the corresponding Stokes flow and therefore inherits the lower bounds of \cite{DLTZ3}.
\end{remark}

The proof of Theorem \ref{thm:upper} rests on three ingredients. The first is a new decomposition of the solution: after extracting the regular part, the singularity is carried entirely by the coefficient differences $C_1^\alpha-C_2^\alpha$ multiplying the explicit Stokes profiles of \cite{DLTZ1}, while the nonlinear remainder satisfies an inhomogeneous Navier--Stokes system with zero boundary data on the inclusions. The equilibrium conditions \eqref{sto-2} then give, through a Cramer-rule analysis of the resistance matrix, the sharp bounds $|C_1^1-C_2^1|,\,|C_1^3-C_2^3|\le C\sqrt{\varepsilon}$ and $|C_1^2-C_2^2|\le C\varepsilon^{3/2}$, which render the convective forcing of the remainder subleading at the singular scale. The second ingredient is a closure mechanism for the forcing class. We introduce two structural conditions on polynomial vector fields---Condition S for the Stokes corrections and the weaker Condition T for the nonlinear forcings---and show that quadratic interactions map S into T, while every Stokes solution with T-forcing admits polynomial approximations of arbitrary order satisfying S, by a refinement of the estimates of \cite{DLTZ1} with explicit dependence on the polynomial degree. Each step of the iteration then compares the solution with the solution of a Stokes system carrying the same forcing, instead of subtracting auxiliary profiles as in the linear theory: the error gains one power of the gap width, the polynomial structure is restored for the next step, and the procedure closes at arbitrary order. The third ingredient is a family of local higher-order estimates for the inhomogeneous Navier--Stokes system in the neck region: after the neck is rescaled to unit size, the convective terms acquire a factor $\delta^{1/2}$ and are absorbed as perturbations of the Stokes operator through $W^{k,p}$ estimates, interpolation, and a Caccioppoli-type energy iteration, which controls the coupling between derivative orders. The decomposition is different from that of \cite{LZ}; the closure mechanism and the higher-order local estimates are new.

In this paper we restrict attention to the two-dimensional case, where at each step of the iteration the new forcing terms can be checked directly: they remain in the admissible class of the higher-order Stokes estimates and gain one power of the local gap width. In three dimensions, however, the Stokes higher-order theory imposes more delicate structural conditions on the forcing, and the convective interaction becomes substantially more intricate, so that the corresponding verification requires a separate and substantial analysis. We will address the three-dimensional case in a forthcoming work.

The paper is organized as follows. Section \ref{sec:2} establishes the Stokes estimates with polynomial forcing and the local higher-order estimates for the inhomogeneous Navier--Stokes system in the neck region. Section \ref{sec:3} carries out the decomposition of the solution and determines the rigid-motion coefficients. Section \ref{sec:4} implements the iterative comparison scheme. Section \ref{sec:5} proves the upper bounds of Theorem \ref{thm:upper} and the matching lower bounds.

\section{Higher-order estimates for the Stokes and Navier--Stokes systems in the neck region}\label{sec:2}

The purpose of this section is to establish the two classes of estimates required for the proof of Theorem \ref{thm:upper}: bounds for the Stokes system with polynomial forcing, which generate the polynomial corrections in the iteration of Section \ref{sec:4}, and local bounds for the inhomogeneous Navier--Stokes system, which control the remaining non-polynomial errors. Subsection \ref{sec:2.2} is devoted to the former. We first recall from \cite{DLTZ1} the higher-order estimates for general forcing terms (Proposition \ref{prop3.3}), and then prove Proposition \ref{propstoke}, a refinement for polynomial forcing in which the estimates depend explicitly on the polynomial degrees; this explicit dependence is essential for constructing the polynomial approximations of arbitrary order used in the iteration. Subsection \ref{sec:2.1} is devoted to the latter and establishes Proposition \ref{keyprop2}, valid for both $d=2$ and $d=3$: at the rescaled level, the nonlinear terms can be controlled in a way that preserves the leading Stokes-type singular behavior.

\subsection{Stokes estimates with polynomial forcing}\label{sec:2.2}

Consider the Stokes equations in the neck region with zero boundary data:
\begin{equation}\label{w1}
\begin{cases}
-\mu\Delta{\bf u}+\nabla p={\bf f} & \text{in } \Omega_{2R},\\
\nabla\cdot {\bf u}=0 & \text{in } \Omega_{2R},\\
{\bf u}=0 & \text{on } \Gamma^+_{2R}\cup\Gamma^-_{2R}.
\end{cases}
\end{equation}
The following result from \cite{DLTZ1} reduces the higher derivative bounds for $({\bf u},p)$ to the regularity of ${\bf f}$.

\begin{prop}[\cite{DLTZ1}, Proposition 2.1]\label{prop3.3}
Let ${\bf u}\in H^{1}(\Omega_{\frac{3}{2}R})\cap L^{\infty}(\Omega_{2R}\setminus\Omega_{R})$ and $p\in L^{\infty}(\Omega_{2R}\setminus\Omega_{R})$ solve \eqref{w1}. If
\[
|\nabla^k{\bf f}(x)|\leq C\delta(x_1)^{l-k}, \quad 0\le k\leq m, \quad l\ge -\frac{3}{2},
\quad x\in\Omega_{2R},
\]
then
\[
\|\nabla{\bf u}\|_{L^{\infty}(\Omega_{\delta(z_1)/2}(z))}\leq C\delta(z_1)^{l+1}, \quad z\in \Omega_{R},
\]
and, for $m\ge2$,
\[
\|\nabla^{m}{\bf u}\|_{L^{\infty}(\Omega_{\delta(z_1)/2}(z))}+\|\nabla^{m-1}p\|_{L^{\infty}(\Omega_{\delta(z_1)/2}(z))}\leq C\delta(z_1)^{l+2-m}, \quad z\in \Omega_{R}.
\]
\end{prop}

When the components of ${\bf f}$ are polynomials in $x_2$,
\begin{equation}\label{f1}
{\bf f}=
\begin{pmatrix}
\sum\limits_{i=0}^l S_i(x_1)x_2^i\\[4mm]
\sum\limits_{i=0}^{l'} \tilde{S}_i(x_1)x_2^i
\end{pmatrix},
\end{equation}
sharper bounds are available. The following proposition gives explicit dependence on the polynomial degrees; its proof occupies the remainder of this subsection.

\begin{prop}\label{propstoke} 
Let $({\bf u},p)$ solve \eqref{w1}--\eqref{f1}. Assume that for all $k\ge0$,
\begin{equation}\label{f22}
|S_i^{(k)}(x_1)|\leq C\delta(x_1)^{\beta-i-\frac k2}, \quad |\tilde{S}_i^{(k)}(x_1)|\leq C\delta(x_1)^{\beta'-i-\frac{k}{2}}, \quad x=(x_1,x_2)\in\Omega_{2R}.
\end{equation}
Then, for $z=(z_1,z_2)\in\Omega_{R}$,
\[
|\nabla{\bf u}(z)|\le C\delta(z_1)^{\beta+1}+C\delta(z_1)^{\beta^{\prime}+\frac{3}{2}},
\]
and, for $m\ge2$,
\[
|\nabla^{m}{\bf u}(z)|+|\nabla^{m-1}p(z)|\le C
\begin{cases}
\delta(z_1)^{\beta-m+2},& m\le l+2,\\
\delta(z_1)^{\beta+1-\frac{m}{2}-\frac{l}{2}},&m\ge l+3
\end{cases}
+ C
\begin{cases}
\delta(z_1)^{\beta'-m+\frac52},& m\le l'+3,\\
\delta(z_1)^{\beta'+\frac32-\frac{m}{2}-\frac{l'}{2}},&m\ge l'+4.
\end{cases}
\]
\end{prop}

Introduce the modified Keller-type function $k\in C^{\infty}(\mathbb{R}^2)$,
\[
k(x)=\frac{x_2-\frac12(h_1-h_2)(x_1)}{\delta(x_1)} \quad\text{in }\Omega_{2R},
\]
which satisfies $k=\frac12$ on $\Gamma_{2R}^+$ and $k=-\frac12$ on $\Gamma_{2R}^-$. Consequently,
\[
k+\frac12=
\begin{cases}
1 & \text{on } \Gamma_{2R}^+,\\
0 & \text{on } \Gamma_{2R}^-,
\end{cases}
\qquad k^2(x)-\frac14=0 \quad\text{on } \Gamma_{2R}^+\cup\Gamma_{2R}^-.
\]

\begin{proof}[Proof of Proposition \ref{propstoke}]
The proof proceeds by constructing auxiliary functions $({\bf v},\bar p)$ that cancel the leading terms of ${\bf f}$, reducing the problem to a regular remainder handled by Proposition \ref{prop3.3}. We treat the case $({\bf f})^{(2)}=0$; the general case follows by superposition.

Assume $({\bf f})^{(2)}=0$. Set
\begin{equation}\label{bfvgz}
\begin{split}
({\bf v})^{(1)}(x)&=\Big(\sum\limits_{i=0}^{l}F_{i}(x_1)x_2^{i}+\tilde{F}(x_1)\Big)\big(k(x)^2-\frac14\big), \\
({\bf v})^{(2)}(x)&=\Big(\sum\limits_{i=0}^{l+1}E_{i}(x_1)x_2^{i}+\tilde{E}(x)\Big)\big(k(x)^2-\frac14\big).
\end{split}
\end{equation}
The functions $F_i$ are determined by requiring that the $x_2$-derivatives of $({\bf v})^{(1)}$ cancel $({\bf f})^{(1)}$:
\begin{equation}\label{cancelf1l1}
\mu\partial_{x_2}^2\Big(\sum\limits_{i=0}^{l}F_{i}(x_1)x_2^{i}\Big(k^2(x)-\frac14\Big)\Big)=-\sum\limits_{i=0}^l S_i(x_1)x_2^i.
\end{equation}
Comparing coefficients of $x_2^i$ yields the recurrence
\[
F_i(x_1)=\frac{-S_i(x_1)\delta(x_1)^2}{\mu(i+1)(i+2)}+(h_1-h_2)(x_1)F_{i+1}(x_1)+\frac14(\varepsilon+2h_1)(\varepsilon+2h_2)F_{i+2}(x_1),
\]
with $F_i\equiv0$ for $i\notin\{0,\dots,l\}$. By \eqref{f22},
\begin{equation}\label{estfi}
|F_i^{(k)}(x_1)|\leq C\delta(x_1)^{\beta+2-i-\frac k2}.
\end{equation}

The coefficients $E_i$ are chosen so that $\nabla\cdot{\bf v}=0$ up to a remainder independent of $x_2$. Direct computation gives
\begin{align*}
E_i(x_1)&=E_{i+1}(x_1)(h_1-h_2)(x_1)+\frac14(\varepsilon+2h_1)(\varepsilon+2h_2)E_{i+2}(x_1)\\
&\quad+\frac{\delta(x_1)^2}{i+2}\Big(\delta(x_1)^{-2}\big(F_{i-1}-F_i(h_1-h_2)-\tfrac14(\varepsilon+2h_1)(\varepsilon+2h_2)F_{i+1}\big)\Big)',
\end{align*}
for $i=0,\dots,l+1$, with $E_i=0$ outside this range. This ensures
\[
\partial_{x_1}\Big(\sum\limits_{i=0}^{l}F_{i}x_2^{i}(k^2(x)-\tfrac14)\Big)+\partial_{x_2}\Big(\sum\limits_{i=0}^{l+1}E_{i}x_2^{i}(k^2(x)-\tfrac14)\Big)=R(x_1),
\]
where
\[
R(x_1)=-\frac{(h_1-h_2)}{\delta^2}E_0-\frac{(\varepsilon+2h_1)(\varepsilon+2h_2)}{4\delta^2}E_1-\Big(F_0\frac{(\varepsilon+2h_1)(\varepsilon+2h_2)}{4\delta^2}\Big)'.
\]
From \eqref{estfi} we obtain
\begin{equation}\label{estei}
|E_i^{(k)}|\leq C\delta(x_1)^{\beta+\frac52-i-\frac k2}, \quad |R^{(k)}|\leq C\delta(x_1)^{\beta+\frac32-\frac k2}.
\end{equation}

It remains to choose $\tilde F(x_1)$ and $\tilde E(x)$ so that
\[
\nabla\cdot\begin{pmatrix}
\tilde{F}(x_1)(k^2(x)-\frac14)\\[2mm]
\tilde{E}(x)(k^2(x)-\frac14)
\end{pmatrix}=-R(x_1).
\]
Following \cite[(3.34)--(3.38)]{DLTZ1}, set
\begin{equation}\label{un7}    
\tilde{F}(x_1) = \frac{6}{\delta(x_1)}\int_0^{x_1} \delta(y) R(y)\,dy, \quad
\tilde{E}(x) = -2\delta(x_1)R(x_1)k(x) - \delta(x_1)\partial_{x_1}k(x)\tilde{F}(x_1).
\end{equation}
Writing $\tilde E(x)=P(x_1)x_2+Q(x_1)$, one finds from \eqref{estei} that
\begin{equation}\label{un8.5}
|\tilde{F}^{(k)}|\le C\delta(x_1)^{\beta+2-\frac k2}, \quad |P^{(k)}|\le C\delta(x_1)^{\beta+\frac{3}{2}-\frac k2}, \quad |Q^{(k)}|\le C\delta(x_1)^{\beta+\frac{5}{2}-\frac k2}.
\end{equation}
By \eqref{estfi}, \eqref{estei}, and \eqref{un8.5}, the term $2\tilde{F}/\delta^2$ is of order $\delta(x_1)^\beta$ and becomes the new leading term in ${\bf f}+\mu\Delta{\bf v}$.

We now construct $\bar p=\hat p+\tilde p$ to cancel this leading term. Set
\begin{equation}\label{defhp}
\hat{p}(x_1)=2\mu\int_0^{x_1}\frac{\tilde{F}(y)}{\delta(y)^2}\,dy,
\end{equation}
so that $\partial_{x_1}\hat p= 2\mu\tilde F/\delta^2$ and $|\hat p^{(k)}|\le C\delta(x_1)^{\beta+\frac12-\frac k2}$. By \eqref{bfvgz}, \eqref{cancelf1l1}, \eqref{un7}, and \eqref{defhp},
\begin{equation}\label{un10}
{\bf f}+\mu\Delta{\bf v}-\nabla\hat p=
\begin{pmatrix}
\sum\limits_{i=0}^{l+2}M_i(x_1)x_2^{i}\\[2mm]
\sum\limits_{i=0}^{l+3}N_i(x_1)x_2^{i}+\sum\limits_{i=0}^{l+1}J_i(x_1)x_2^{i}
\end{pmatrix},
\end{equation}
where $\sum N_i x_2^i=\mu\partial_{x_1}^2({\bf v})^{(2)}$ and $\sum J_i x_2^i=\mu\partial_{x_2}^2({\bf v})^{(2)}$. From \eqref{estei} and \eqref{un8.5},
\begin{equation}\nn
|M_i^{(k)}|\le C\delta(x_1)^{\beta-i+1-\frac{k}{2}}, \quad |N_i^{(k)}|\le C\delta(x_1)^{\beta-i+\frac{3}{2}-\frac{k}{2}}, \quad |J_i^{(k)}|\le C\delta(x_1)^{\beta-i+\frac{1}{2}-\frac{k}{2}}.
\end{equation}
The leading term in the second component of \eqref{un10} is $\sum J_i x_2^i$. We remove it by setting
\begin{equation}\label{tilpl}
\tilde{p}(x)=\sum\limits_{i=0}^{l+1}\frac{J_{i}(x_1)}{i+1}x_2^{i+1},
\end{equation}
so that $\partial_{x_2}\tilde p=\sum J_i x_2^i$. One verifies that \eqref{bfvgz}, \eqref{cancelf1l1}, \eqref{un7}, \eqref{defhp}, and \eqref{tilpl} yield
\begin{equation}\label{vdeguji}
\begin{split}
|\partial_{x_1}^k\partial_{x_2}^s({\bf v})^{(1)}|&\le C\delta(x_1)^{\beta+2-\frac{k}{2}-s}, \quad 0\le s\le l+2; \qquad \partial_{x_2}^s({\bf v})^{(1)}=0, \quad s\ge l+3;\\
|\partial_{x_1}^k\partial_{x_2}^s({\bf v})^{(2)}|&\le C\delta(x_1)^{\beta+\frac{5}{2}-\frac{k}{2}-s}, \quad 0\le s\le l+3; \qquad \partial_{x_2}^s({\bf v})^{(2)}=0, \quad s\ge l+4,
\end{split}
\end{equation}
and
\begin{equation}\label{fdedy}
{\bf f}+\mu\Delta {\bf v}-\nabla \bar{p}=
\begin{pmatrix}
\sum\limits_{i=0}^{l+2} G_i(x_1)x_2^i\\[2mm]
\sum\limits_{i=0}^{l+3} H_i(x_1)x_2^i
\end{pmatrix},
\qquad
|G_i^{(k)}|+|H_i^{(k)}|\le C\delta(x_1)^{\beta+1-i-\frac k2}.
\end{equation}

Set ${\bf w}={\bf u}-{\bf v}$ and $q=p-\bar p$. Then $({\bf w},q)$ satisfies \eqref{w1} with the right-hand side given by \eqref{fdedy}. Since $\beta$ and $l$ are arbitrary, the preceding construction can be iterated. Define ${\bf f}_0={\bf f}$ and
\[
{\bf f}_{j}={\bf f}_{j-1}+\mu\Delta{\bf v}_{j}-\nabla\bar{p}_{j}, \quad j\ge 1.
\]
By \eqref{fdedy}, the sequence $({\bf v}_j,\bar p_j)$ satisfies
\begin{equation}\nn
|{\bf f}_{j}|\leq C\delta(x_1)^{\beta+j}, \quad |\nabla^k{\bf f}_{j}|\leq C\delta(x_1)^{\beta+j-k},
\end{equation}
and the analogues of \eqref{vdeguji} with $\beta$ replaced by $\beta+j$. Summing $m-2-[\beta]$ steps and applying Proposition \ref{prop3.3} to the remainder gives
\begin{equation}\label{u11-vkest}
\|\nabla^{m}({\bf u} -{\bf v}^{m-2-[\beta]})\|_{L^{\infty}(\Omega_{\delta(z_1)/2}(z))} \le C, \quad
\|\nabla^{m-1}(p -\bar{p}^{m-2-[\beta]})\|_{L^{\infty}(\Omega_{\delta(z_1)/2}(z))} \le C,
\end{equation}
where ${\bf v}^{m-2-[\beta]}=\sum\limits_{j=1}^{m-2-[\beta]}{\bf v}_j$. The estimates \eqref{vdeguji} for the sum imply
\begin{align*}
|\nabla^{m}{\bf v}^{m-2-[\beta]}(z)|+|\nabla^{m-1}\bar{p}^{m-2-[\beta]}(z)|&\le C\delta(z_1)^{\beta-m+2}, && m\le l+2,\\
|\nabla^{m}{\bf v}^{m-2-[\beta]}(z)|+|\nabla^{m-1}\bar{p}^{m-2-[\beta]}(z)|&\le C\delta(z_1)^{\beta+1-\frac{m}{2}-\frac{l}{2}}, && m\ge l+3.
\end{align*}
Together with \eqref{u11-vkest}, this yields
\begin{equation}\label{zzjl1}
|\nabla^m{\bf u}|+|\nabla^{m-1}p|\le C
\begin{cases}
\delta(x_1)^{\beta-m+2},& m\le l+2,\\
\delta(x_1)^{\beta+1-\frac{m}{2}-\frac{l}{2}},&m\ge l+3.
\end{cases}
\end{equation}

When $({\bf f})^{(1)}=0$, set $p_a=\sum\limits_{i=0}^{l'}\frac{\tilde S_i}{i+1}x_2^{i+1}$ so that $\partial_{x_2}p_a=({\bf f})^{(2)}$. Then ${\bf f}_a={\bf f}-\nabla p_a$ has $({\bf f}_a)^{(2)}=0$ and $({\bf f}_a)^{(1)}=\sum\limits_{i=0}^{l'}\frac{\tilde S_i'}{i+1}x_2^{i+1}$. Applying the previous argument to ${\bf f}_a$ gives
\begin{equation}\label{zzjl2}
|\nabla^m{\bf u}|+|\nabla^{m-1}p|\le C
\begin{cases}
\delta(x_1)^{\beta'-m+\frac52},& m\le l'+3,\\
\delta(x_1)^{\beta'+\frac32-\frac{m}{2}-\frac{l'}{2}},&m\ge l'+4.
\end{cases}
\end{equation}
Adding \eqref{zzjl1} and \eqref{zzjl2} completes the proof.
\end{proof}

\begin{remark}
Proposition \ref{propstoke} shows that once the polynomial structure of ${\bf f}$ is known, the higher-order derivative estimates follow directly. If the boundary data on $\Gamma_{2R}^\pm$ are nonzero, one extends the solution by subtracting an auxiliary function built from the Keller function $k(x)$ with the same boundary values, then applies the proposition to the remainder.
\end{remark}

\subsection{Local estimates for the Navier--Stokes system}\label{sec:2.1}

Although Theorem \ref{thm:upper} is stated in two dimensions, the local estimates of this subsection remain valid for both $d=2$ and $d=3$. We work in the general setting $x=(x',x_d)\in\mathbb{R}^d$ and consider the inhomogeneous Navier--Stokes system in the neck region:
\begin{equation}\label{p1}
\begin{cases}
\mu \Delta {\bf w} = \nabla q + {\bf w} \cdot \nabla {\bf w} + \tilde{{\bf v}} \cdot \nabla {\bf w} + {\bf w} \cdot \nabla \tilde{{\bf v}} - {\bf f} & \text{in } \Omega_{2R}, \\
\nabla \cdot {\bf w} = 0 & \text{in } \Omega_{2R}, \\
{\bf w} = 0 & \text{on } \Gamma_{2R}^\pm,
\end{cases}
\end{equation}
where $\tilde{{\bf v}}$ and ${\bf f}$ are given. The convective terms couple derivatives of different orders, so the linear iteration of Proposition \ref{propstoke} does not apply directly. The following proposition provides the required bounds.

\begin{prop}\label{keyprop2}
Let $ {\bf w} \in H^1(\Omega_{\frac{3}{2}R}) \cap L^\infty(\Omega_{2R} \setminus \Omega_R) $ and $ q \in L^\infty(\Omega_{2R} \setminus \Omega_R) $ solve \eqref{p1}. Assume that for all $k\ge0$,
\[
|\nabla^k \tilde{{\bf v}}(x)| \leq C\delta(x')^{-\frac12-k},\quad |\nabla^k {\bf f}(x)| \leq C \delta(x')^{l-k}, \quad l \geq -\frac{3}{2}, \quad x \in \Omega_{2R}.
\]
Then
\[
\|\nabla {\bf w}\|_{L^\infty(\Omega_{\delta(z')/2}(z))} \leq C\delta(z')^{l+1}, \quad z \in \Omega_R,
\]
and, for $m\ge1$,
\[
\|\nabla^{m+1} {\bf w}\|_{L^\infty(\Omega_{\delta(z')/2}(z))} + \|\nabla^m q\|_{L^\infty(\Omega_{\delta(z')/2}(z))} \leq C \delta(z')^{l+1-m}, \quad z \in \Omega_R.
\]
\end{prop}

The proof relies on Proposition \ref{L_infty-esti}, Lemma \ref{lemma2}, and Lemma \ref{lemma2.8} below. We begin by recalling two standard tools.

\begin{theorem}[\cite{GaldiBook}, Theorem IV.5.1]\label{lq}
Let $\Omega\subset\mathbb{R}^d$, $d\ge2$, be a domain with a boundary portion $\sigma$ of class $C^{m+2}$, $m\ge0$. Let $\Omega_0\Subset\Omega$ be a bounded subdomain with $\partial\Omega_0\cap\partial\Omega\subset\sigma$. Let
\[
{\bf u}\in W^{1,q}(\Omega_0), \quad p\in L^q(\Omega_0), \quad 1<q<\infty,
\]
satisfy
\[
(\nabla{\bf u},\nabla\psi)=-\langle{\bf f},\psi\rangle+(p,\nabla\cdot\psi), \quad (\mathbf u,\nabla\varphi)=0,
\]
for all $\psi,\varphi\in C_0^\infty(\Omega_0)$, and ${\bf u}=0$ on $\sigma$. If ${\bf f}\in W^{m,q}(\Omega_0)$, then ${\bf u}\in W^{m+2,q}(\Omega')$, $p\in W^{m+1,q}(\Omega')$ for any $\Omega'\Subset\Omega$ with $\partial\Omega'\cap\partial\Omega\Subset\sigma$, and
\[
\|{\bf u}\|_{W^{m+2,q}(\Omega')}+\|p\|_{W^{m+1,q}(\Omega')}\le C\bigl(\|{\bf f}\|_{W^{m,q}(\Omega_0)}+\|{\bf u}\|_{W^{1,q}(\Omega_0)}+\|p\|_{L^q(\Omega_0)}\bigr).
\]
\end{theorem}

\begin{lemma}[\cite{GaldiBook}, Chapter V, Lemma 3.1]\label{itera}
Let $f$ be a nonnegative bounded function on $[\tau_0,\tau_1]$. Suppose that for $\tau_0\le t<s\le\tau_1$,
\[
f(t)\le A(s-t)^{-a}+B+\theta f(s),
\]
where $A,B,a,\theta$ are nonnegative constants with $0\le\theta<1$. Then for all $\tau_0\le\rho<R\le\tau_1$,
\[
f(\rho)\le c\bigl(A(R-\rho)^{-a}+B\bigr),
\]
where $c$ depends only on $a$ and $\theta$.
\end{lemma}

The main step is a local $W^{m,\infty}$ estimate obtained by rescaling the neck to unit size and combining the Stokes $W^{k,p}$ theory with interpolation and iteration to control the nonlinear terms.

\begin{prop}\label{L_infty-esti}
Assume the hypotheses of Proposition \ref{keyprop2} and, in addition, that for $z\in\Omega_R$,
\begin{equation}\label{tj1}
\|\nabla {\bf w}\|_{L^2(\Omega_{\delta(z')}(z))} \leq C \delta(z')^{\frac{d-1}{2}},\qquad |\nabla^j {\bf f}(x)| \leq C \delta(x')^{-\frac32-j}, \quad x\in\Omega_{2R}, \quad j\ge0.
\end{equation}
Then
\[
\|\nabla{\bf w}\|_{L^{\infty}(\Omega_{\delta(z')/2}(z))}\le C\delta(z')^{-\frac{d}{2}}\|\nabla{\bf w}\|_{L^2(\Omega_{\delta(z')}(z))}+C\delta(z')\|{\bf f}\|_{L^{\infty}(\Omega_{\delta(z')}(z))},
\]
and, for $m\ge1$,
\begin{equation}\label{gj1111}
\begin{aligned}
&\|\nabla^{m+1}{\bf w}\|_{L^{\infty}(\Omega_{\delta(z')/2}(z))}+\|\nabla^mq\|_{L^{\infty}(\Omega_{\delta(z')/2}(z))}\\
&\le C\delta(z')^{-m-1}\Bigl(\delta(z')^{1-\frac{d}{2}}\|\nabla{\bf w}\|_{L^2(\Omega_{\delta(z')}(z))}+\sum\limits_{j=0}^{m}\delta(z')^{2+j}\|\nabla^{j}{\bf f}\|_{L^{\infty}(\Omega_{\delta(z')}(z))}\Bigr).
\end{aligned}
\end{equation}
\end{prop}

\begin{proof}
We argue by induction. The cases $m=0,1$ follow from \cite[Proposition 3.5]{LZ}. Assume that \eqref{gj1111} holds up to some $m\ge1$; we prove it for $m+1$. The induction hypothesis and \eqref{tj1} give
\begin{equation}\label{ys}
\|\nabla^{l}{\bf w}\|_{L^{\infty}(\Omega_{\delta(z')/2}(z))}\le C\delta(z')^{\frac12-l}, \quad 0\le l\le m.
\end{equation}

For $z\in\Omega_R$, rescale by
\[
x'-z'=\delta(z')y', \qquad x_d=\delta(z')y_d,
\]
which maps $\Omega_{\delta(z')}(z)$ into a domain $Q_1$ of unit size, where
\[
Q_{r}=\Bigl\{y\in\mathbb{R}^{d}: -\frac{\varepsilon}{2\delta}-\frac{h_{2}(\delta y'+z')}{\delta}<y_{d}<\frac{\varepsilon}{2\delta}+\frac{h_{1}(\delta y'+z')}{\delta},\; |y'|<r\Bigr\}, \quad \delta=\delta(z'),
\]
with boundaries $\hat\Gamma_1^\pm$. Set
\[
\mathcal{W}(y)={\bf w}(z'+\delta y',\delta y_d), \quad \mathcal{G}(y)=\delta q(z'+\delta y',\delta y_d),
\]
\[
\mathcal{F}(y)=\delta^2{\bf f}(z'+\delta y',\delta y_d), \quad \tilde{\mathcal{V}}(y)=\tilde{{\bf v}}(z'+\delta y',\delta y_d),
\]
and $\mathcal{G}_1=\frac{1}{|Q_1|}\int_{Q_1}\mathcal{G}$. Then \eqref{p1} becomes
\[
\begin{cases}
-\mu\Delta\mathcal{W}+\nabla(\mathcal{G}-\mathcal{G}_1)=\mathcal{F}-\mathcal{M} & \text{in } Q_1,\\
\nabla\cdot\mathcal{W}=0 & \text{in } Q_1,\\
\mathcal{W}=0 & \text{on } \hat\Gamma_1^\pm,
\end{cases}
\]
where $\mathcal{M}=\delta(\tilde{\mathcal{V}}\cdot\nabla\mathcal{W}+\mathcal{W}\cdot\nabla\tilde{\mathcal{V}}+\mathcal{W}\cdot\nabla\mathcal{W})$. By Theorem \ref{lq} with $q=4$,
\begin{equation}\label{thm1}
\begin{aligned}
&\|\mathcal{W}\|_{W^{m+2,4}(Q_{1/2})}+\|\mathcal{G}-\mathcal{G}_1\|_{W^{m+1,4}(Q_{1/2})}\\
&\quad\le C\bigl(\|\mathcal{F}\|_{W^{m,4}(Q_1)}+\|\mathcal{M}\|_{W^{m,4}(Q_1)}+\|\mathcal{W}\|_{W^{1,4}(Q_1)}+\|\mathcal{G}-\mathcal{G}_1\|_{L^4(Q_1)}\bigr).
\end{aligned}
\end{equation}

We estimate $\|\mathcal{M}\|_{W^{m,4}}$. By definition,
\begin{align*}
\|\mathcal{M}\|_{W^{m,4}}&\le C\delta\bigl(\|\tilde{\mathcal{V}}\cdot\nabla\mathcal{W}\|_{W^{m,4}}+\|\mathcal{W}\cdot\nabla\tilde{\mathcal{V}}\|_{W^{m,4}}+\|\mathcal{W}\cdot\nabla\mathcal{W}\|_{W^{m,4}}\bigr)\\
&:=C(\mathrm{I}_1+\mathrm{I}_2+\mathrm{I}_3).
\end{align*}
Since $|\nabla^k\tilde{{\bf v}}|\le C\delta(x')^{-\frac12-k}$, we have $\|\delta\nabla^i\tilde{\mathcal{V}}\|_{L^\infty}\le C$ for all $i\ge0$. Hence
\begin{equation}\label{art1}
\mathrm{I}_1\le C\sum\limits_{i+j\le m+1,\,j\ge1}\|\nabla^j\mathcal{W}\|_{L^4}\le C\|\mathcal{W}\|_{W^{m+1,4}},
\end{equation}
and similarly
\begin{equation}\label{art2}
\mathrm{I}_2\le C\|\mathcal{W}\|_{W^{m,4}}.
\end{equation}

To bound $\mathrm{I}_3$, we first prove by induction that
\begin{equation}\label{fact1}
\|\mathcal{W}\cdot\nabla\mathcal{W}\|_{W^{m,4}}\le C\delta(z')^{\frac12}\bigl(1+\delta(z')^{-1}\bigr)\|\mathcal{W}\|_{W^{m+2,4}}.
\end{equation}
For $m=0$, the Sobolev embedding and Poincar\'e inequality give
\[
\|\mathcal{W}\cdot\nabla\mathcal{W}\|_{L^4}\le C\|\mathcal{W}\|_{L^6}\|\nabla\mathcal{W}\|_{L^{12}}\le C\|\mathcal{W}\|_{W^{1,2}}\|\nabla\mathcal{W}\|_{W^{1,4}}\le C\|\nabla\mathcal{W}\|_{L^2}\|\mathcal{W}\|_{W^{2,4}}.
\]
By \eqref{tj1}, $\|\nabla\mathcal{W}\|_{L^2(Q_1)}=\delta(z')^{1-\frac d2}\|\nabla{\bf w}\|_{L^2(\Omega_{\delta(z')}(z))}\le C\delta(z')^{\frac12}$, so \eqref{fact1} holds for $m=0$. Assume it holds for some $k\ge0$. Then
\begin{equation}\label{yl1}
\|\mathcal{W}\cdot\nabla\mathcal{W}\|_{W^{k+1,4}}\le C\delta(z')^{\frac12}\bigl(1+\delta(z')^{-1}\bigr)\|\mathcal{W}\|_{W^{k+2,4}}+\|\nabla^{k+1}(\mathcal{W}\cdot\nabla\mathcal{W})\|_{L^4}.
\end{equation}
The last term satisfies
\begin{align*}
\|\nabla^{k+1}(\mathcal{W}\cdot\nabla\mathcal{W})\|_{L^4}&\le C\|\mathcal{W}\|_{L^4}\|\nabla^{k+2}\mathcal{W}\|_{L^4}+C\!\!\sum\limits_{\substack{i+j=k+2\\i,j>1}}\!\!\|\nabla^i\mathcal{W}\|_{L^4}\|\nabla^j\mathcal{W}\|_{L^4}:=\mathrm{II}_1+\mathrm{II}_2.
\end{align*}
For $\mathrm{II}_1$, using H\"older and Sobolev embeddings as above,
\begin{equation}\label{yl3}
\mathrm{II}_1\le C\|\mathcal{W}\|_{L^6}\|\nabla^{k+2}\mathcal{W}\|_{L^{12}}\le C\|\nabla\mathcal{W}\|_{L^2}\|\mathcal{W}\|_{W^{k+3,4}}\le C\delta(z')^{\frac12}\|\mathcal{W}\|_{W^{k+3,4}}.
\end{equation}
For $\mathrm{II}_2$, \eqref{tj1} and \eqref{ys} imply $\|\nabla^l\mathcal{W}\|_{L^\infty}\le C\delta(z')^{-\frac12}$ for $1\le l\le m$. Thus
\begin{equation}\label{yl4}
\mathrm{II}_2\le C\sum\limits_{\substack{i+j=k+2\\1<i\le j}}\|\nabla^i\mathcal{W}\|_{L^\infty}\|\nabla^j\mathcal{W}\|_{L^4}\le C\delta(z')^{-\frac12}\|\mathcal{W}\|_{W^{k+1,4}}.
\end{equation}
Combining \eqref{yl3} and \eqref{yl4} with \eqref{yl1} yields \eqref{fact1} for $k+1$, completing the induction. Consequently,
\[
\mathrm{I}_3\le C\delta(z')\|\mathcal{W}\cdot\nabla\mathcal{W}\|_{W^{m,4}}\le C\delta(z')^{\frac12}\bigl(1+\delta(z')\bigr)\|\mathcal{W}\|_{W^{m+2,4}}.
\]
Together with \eqref{art1} and \eqref{art2}, this gives
\begin{equation}\label{iii}
\|\mathcal{M}\|_{W^{m,4}}\le C\delta(z')^{\frac12}\|\mathcal{W}\|_{W^{m+2,4}}+C\|\mathcal{W}\|_{W^{m+1,4}}.
\end{equation}

Substituting \eqref{iii} into \eqref{thm1} and using the Nirenberg--Gagliardo inequality
\[
\|\mathcal{W}\|_{W^{m+1,4}}\le\theta_0\|\mathcal{W}\|_{W^{m+2,4}}+C(\theta_0)\|\mathcal{W}\|_{L^4}, \quad 0<\theta_0<1,
\]
we obtain
\begin{align*}
&\|\mathcal{W}\|_{W^{m+2,4}(Q_{1/2})}+\|\mathcal{G}-\mathcal{G}_1\|_{W^{m+1,4}(Q_{1/2})}\\
&\quad\le C\bigl(\delta(z')^{\frac12}+\theta_0\bigr)\|\mathcal{W}\|_{W^{m+2,4}}+C\bigl(\|\mathcal{F}\|_{W^{m,4}}+\|\mathcal{G}-\mathcal{G}_1\|_{L^4}\bigr)+C(\theta_0)\|\mathcal{W}\|_{L^4}.
\end{align*}
Taking $\varepsilon$ and $\theta_0$ small enough that $C(\delta(z')^{\frac12}+\theta_0)\le\frac12$, and using $\|\mathcal{W}\|_{L^4}\le C\|\nabla\mathcal{W}\|_{L^2}$, Lemma \ref{itera} yields
\begin{equation}\nn
\|\mathcal{W}\|_{W^{m+2,4}(Q_{1/2})}+\|\mathcal{G}-\mathcal{G}_1\|_{W^{m+1,4}(Q_{1/2})}\le C\bigl(\|\mathcal{F}\|_{W^{m,4}}+\|\mathcal{G}-\mathcal{G}_1\|_{L^4}+\|\nabla\mathcal{W}\|_{L^2}\bigr).
\end{equation}

It remains to bound the pressure term. By $L^p$ interpolation and the standard $L^2$ estimate for the Stokes pressure (see \cite[Lemma 3.2]{LX1}),
\begin{align}\label{gj12}
\|\mathcal{G}-\mathcal{G}_1\|_{L^4}&\le\theta_1\|\mathcal{G}-\mathcal{G}_1\|_{L^\infty}+\frac{C}{\theta_1}\|\mathcal{G}-\mathcal{G}_1\|_{L^2}\notag\\
&\le\theta_1\|\mathcal{G}-\mathcal{G}_1\|_{L^\infty}+\frac{C}{\theta_1}\bigl(\|\mathcal{F}\|_{L^2}+\|\mathcal{M}\|_{L^2}+\|\nabla\mathcal{W}\|_{L^2}\bigr).
\end{align}
The Poincar\'e and interpolation inequalities, together with the bounds for $\tilde{\mathcal{V}}$ already used, give
\begin{align}\label{gj11}
\|\mathcal{M}\|_{L^2}&\le C\|\nabla\mathcal{W}\|_{L^2}+C\delta(z')^{\frac32}\|\mathcal{W}\|_{W^{1,4}}\le C\theta_1\delta(z')^{\frac32}\|\mathcal{W}\|_{W^{2,4}}+C(\theta_1)\|\nabla\mathcal{W}\|_{L^2}.
\end{align}
Inserting \eqref{gj11} into \eqref{gj12} and using the Sobolev embeddings $W^{m+2,4}\hookrightarrow W^{m+1,\infty}$ and $W^{m+1,4}\hookrightarrow W^{m,\infty}$, we obtain
\[
\|\mathcal{W}\|_{W^{m+1,\infty}(Q_{1/2})}+\|\mathcal{G}-\mathcal{G}_1\|_{W^{m,\infty}(Q_{1/2})}\le C\theta_1\|\mathcal{G}-\mathcal{G}_1\|_{L^\infty}+C(\theta_1)\bigl(\|\mathcal{F}\|_{W^{m,\infty}}+\|\nabla\mathcal{W}\|_{L^2}\bigr).
\]
Taking $\theta_1$ small and applying Lemma \ref{itera} once more gives
\[
\|\mathcal{W}\|_{W^{m+1,\infty}(Q_{1/2})}+\|\mathcal{G}-\mathcal{G}_1\|_{W^{m,\infty}(Q_{1/2})}\le C\bigl(\|\mathcal{F}\|_{W^{m,\infty}}+\|\nabla\mathcal{W}\|_{L^2}\bigr).
\]
Rescaling back yields \eqref{gj1111}.
\end{proof}

Proposition \ref{L_infty-esti} reduces the $W^{m+1,\infty}$ bound for ${\bf w}$ to the local energy $\|\nabla{\bf w}\|_{L^2}$ and the pointwise regularity of ${\bf f}$. The following two lemmas control the local energy in terms of ${\bf f}$.

\begin{lemma}\label{lemma2}
Under the hypotheses of Proposition \ref{keyprop2}, for sufficiently small $\varepsilon$,
\[
\int_{\Omega_{\frac{3}{2}R}} |\nabla {\bf w}|^2\,dx \le C.
\]
\end{lemma}

\begin{proof}
Let $\eta$ be a smooth cutoff with $\eta=1$ on $|x'|<\frac32R$, $\eta=0$ on $|x'|>2R$, and $|\nabla\eta|\le C$. Multiplying \eqref{p1} by $\eta^2{\bf w}$ and integrating by parts gives
\begin{align}\label{p5}
\mu\int_{\Omega_{2R}}\eta^2|\nabla{\bf w}|^2&\le 2\mu\int_{\Omega_{2R}}|\nabla\eta||\eta\nabla{\bf w}||{\bf w}|+\Bigl|\int_{\Omega_{2R}}q\nabla\cdot(\eta^2{\bf w})\Bigr|+\Bigl|\int_{\Omega_{2R}}({\bf w}\cdot\nabla{\bf w})\cdot(\eta^2{\bf w})\Bigr|\notag\\
&\quad+\Bigl|\int_{\Omega_{2R}}(\tilde{{\bf v}}\cdot\nabla{\bf w})\cdot(\eta^2{\bf w})\Bigr|+\Bigl|\int_{\Omega_{2R}}(\eta^2{\bf w})\cdot({\bf w}\cdot\nabla\tilde{{\bf v}})\Bigr|+\Bigl|\int_{\Omega_{2R}}\eta^2{\bf w}\cdot{\bf f}\Bigr|\notag\\
&:=\text{I}_1+\text{I}_2+\text{I}_3+\text{I}_4+\text{I}_5+\text{I}_6.
\end{align}
By H\"older's inequality and standard arguments (see \cite[(2.5)--(2.7)]{DLTZ1}),
\begin{equation}\label{esti1}
\text{I}_1\le\frac{\mu}{2}\int_{\Omega_{2R}}\eta^2|\nabla{\bf w}|^2+C, \quad \text{I}_2\le C, \quad \text{I}_6\le C\Bigl(\int_{\Omega_{\frac{3}{2}R}}|\nabla{\bf w}|^2\Bigr)^{1/2}+C.
\end{equation}
Since $\nabla\cdot{\bf w}=0$, we have $\nabla\cdot(|\mathbf w|^2\mathbf w)=2\mathbf w\cdot\nabla\mathbf w\cdot\mathbf w$, whence
\begin{equation}\label{esti2}
\text{I}_3=\frac12\Bigl|\int_{\Omega_{2R}}\eta^2\nabla\cdot(|\mathbf w|^2\mathbf w)\Bigr|=\Bigl|\int_{\Omega_{2R}\setminus\Omega_R}|\mathbf w|^2\mathbf w\cdot\eta\nabla\eta\Bigr|\le C.
\end{equation}
For $\text{I}_4$, using Young's and Hardy's inequalities and $|\tilde{{\bf v}}|\le C\delta(x')^{-\frac12}$,
\begin{equation}\label{esti3}
\text{I}_4\le\frac{\mu}{4}\int_{\Omega_{2R}}\eta^2|\nabla{\bf w}|^2+C\int_{\Omega_R}|\tilde{{\bf v}}\delta(x')|^2\Bigl|\frac{{\bf w}}{\delta(x')}\Bigr|^2+C\le\frac{\mu}{4}\int_{\Omega_{2R}}\eta^2|\nabla{\bf w}|^2+C(\varepsilon+R^2)\int_{\Omega_R}|\nabla{\bf w}|^2.
\end{equation}
Similarly, since $|\nabla\tilde{{\bf v}}|\le C\delta(x')^{-\frac32}$,
\begin{equation}\label{esti5}
\text{I}_5\le C\int_{\Omega_R}|\nabla\tilde{{\bf v}}\delta(x')^2|\Bigl|\frac{{\bf w}}{\delta(x')}\Bigr|^2+C\le C\sqrt{\varepsilon+R^2}\int_{\Omega_R}|\nabla{\bf w}|^2.
\end{equation}
By \eqref{esti3} and \eqref{esti5}, after shrinking $\varepsilon$ and $R$,
\[
\text{I}_4+\text{I}_5\le\frac{\mu}{4}\int_{\Omega_{2R}}\eta^2|\nabla{\bf w}|^2+\frac{\mu}{8}\int_{\Omega_R}|\nabla{\bf w}|^2.
\]
Inserting this, \eqref{esti1}, and \eqref{esti2} into \eqref{p5} yields
\[
\mu\int_{\Omega_{2R}}\eta^2|\nabla{\bf w}|^2\le\frac{7\mu}{8}\int_{\Omega_{2R}}\eta^2|\nabla{\bf w}|^2+C\Bigl(\int_{\Omega_{\frac{3}{2}R}}|\nabla{\bf w}|^2\Bigr)^{1/2}+C.
\]
Therefore $\int_{\Omega_{\frac{3}{2}R}}|\nabla{\bf w}|^2\le C$.
\end{proof}

\begin{lemma}\label{lemma2.8}
Under the hypotheses of Proposition \ref{keyprop2}, for sufficiently small $\varepsilon$,
\[
\int_{\Omega_{\delta(z')}(z)} |\nabla {\bf w}|^2 \le C \delta(z')^{d+2+2l}, \qquad z\in\Omega_R.
\]
\end{lemma}

\begin{proof}
For $|z'|\le R$ and $0<t<s\le C\sqrt{\delta(z')}$, the Caccioppoli inequality of \cite[Lemma 3.2]{LZ} reads
\begin{equation}\label{lemma2.8.1}
\int_{\Omega_t(z)} |\nabla {\bf w}|^2\le\Bigl(\frac14+\frac{C\delta(z')^2}{(s-t)^2}+\frac18\frac{\delta(z')}{s-t}\Bigr)\int_{\Omega_s(z)} |\nabla {\bf w}|^2+C\bigl((s-t)^2+\delta(z')^2\bigr)\int_{\Omega_s(z)} |{\bf f}|^2.
\end{equation}
Since $|{\bf f}|\le C\delta(x')^l$, a direct calculation gives
\begin{equation}\label{lemma2.8.2}
\int_{\Omega_s(z)} |{\bf f}|^2 \le C s^{d-1}\delta(z')^{2l+1}.
\end{equation}
Set $E(t):=\int_{\Omega_t(z)}|\nabla{\bf w}|^2$. Substituting \eqref{lemma2.8.2} into \eqref{lemma2.8.1} yields
\begin{equation}\label{lemma2.8.3}
E(t)\le\Bigl(\frac14+\frac{c_0\delta(z')^2}{(s-t)^2}+\frac18\frac{\delta(z')}{s-t}\Bigr)E(s)+C\bigl((s-t)^2+\delta(z')^2\bigr)s^{d-1}\delta(z')^{2l+1}.
\end{equation}
Define
\[
k_0:=\Bigl[\frac{1}{8c_0\sqrt{\delta(z')}}\Bigr], \qquad t_i:=\delta(z')+2c_0i\delta(z'), \quad i=0,1,\dots,k_0.
\]
Taking $s=t_{i+1}$ and $t=t_i$ in \eqref{lemma2.8.3} gives
\[
E(t_i)\le\frac{9}{16}E(t_{i+1})+C(i+1)^{d-1}\delta(z')^{2l+d+2}.
\]
Iterating $k_0$ times and using Lemma \ref{lemma2}, we obtain
\[
E(t_0)\le\Bigl(\frac{9}{16}\Bigr)^{k_0}\|\nabla{\bf w}\|_{L^2(\Omega)}^2+C\delta(z')^{d+2+2l}\sum\limits_{i=0}^{k_0-1}\Bigl(\frac{9}{16}\Bigr)^i(i+1)^{d-1}\le C\delta(z')^{d+2+2l}.
\]
Since $t_0=\delta(z')$, this completes the proof.
\end{proof}

\begin{proof}[Proof of Proposition \ref{keyprop2}]
Lemma \ref{lemma2.8} gives $\|\nabla{\bf w}\|_{L^2(\Omega_{\delta(z')}(z))}\le C\delta(z')^{\frac{d-1}{2}+l+1}$. Inserting this and the hypothesis on ${\bf f}$ into Proposition \ref{L_infty-esti} yields the conclusion.
\end{proof}

\section{Decomposition and first-order estimates}\label{sec:3}

In this section we decompose the solution of \eqref{sto}--\eqref{sto-2} into three parts with distinct roles: the singular part, carried by the coefficient differences $C_1^\alpha-C_2^\alpha$ multiplying the Stokes profiles ${\bf u}_1^\alpha$; the regular part ${\bf u}_b$, which has no singularity in the neck by Proposition \ref{propub}; and the nonlinear remainder $({\bf u}_0,p_0)$, which satisfies an inhomogeneous Navier--Stokes system with zero boundary data on the inclusions. The Stokes profiles ${\bf u}_1^\alpha$ and the combination ${\bf u}_b$ were completely analyzed in \cite{DLTZ1}; the new content of this section is twofold. First, we establish the first-order gradient bound for ${\bf u}_0$ by applying Proposition \ref{keyprop2} to the convective forcing ${\bf u}^{\#}\cdot\nabla{\bf u}^{\#}$ (Proposition \ref{propu133D}). Second, substituting the decomposition into the equilibrium conditions \eqref{sto-2} yields a linear system for the coefficients $C_i^\alpha$ governed by the resistance matrix, and a Cramer-rule analysis gives the sharp bounds $|C_1^1-C_2^1|,\,|C_1^3-C_2^3|\le C\sqrt{\varepsilon}$ and $|C_1^2-C_2^2|\le C\varepsilon^{3/2}$. It is these bounds that make the convective forcing subleading at the singular scale and on which the higher-order iteration of Section \ref{sec:4} relies.

Recall that in two dimensions the space of rigid displacements is
$$\Psi=\mathrm{span}\Big\{{\boldsymbol\psi}_{1}=\begin{pmatrix}1 \\ 0\end{pmatrix}, {\boldsymbol\psi}_{2}=\begin{pmatrix}0\\ 1\end{pmatrix}, {\boldsymbol\psi}_{3}=\begin{pmatrix}x_{2}\\ -x_{1}\end{pmatrix}\Big\}.$$
Since $e({\bf u})=0$ in $D_i$, the velocity reduces to a rigid motion inside each inclusion: ${\bf u}=\sum\limits_{\alpha=1}^{3}C_{i}^{\alpha}{\boldsymbol\psi}_{\alpha}$ in $D_i$, $i=1,2$. The solution in $\Omega$ is therefore decomposed as
\begin{align}\label{udecom}
{\bf u}(x)=\sum\limits_{i=1}^{2}\sum\limits_{\alpha=1}^{3}C_i^{\alpha}{\bf u}_{i}^{\alpha}(x)+{\bf u}_{0}(x),\quad p(x)=\sum\limits_{i=1}^{2}\sum\limits_{\alpha=1}^{3}C_i^{\alpha}p_{i}^{\alpha}(x)+p_{0}(x),\quad x\in\Omega,
\end{align}
where $({\bf u}_{i}^{\alpha},p_{i}^{\alpha})$ solve the Stokes systems
\begin{equation}\label{equ_v12D}
\begin{cases}
\mu\Delta{\bf u}_{i}^\alpha=\nabla p_{i}^{\alpha},\quad\nabla\cdot {\bf u}_{i}^{\alpha}=0&\text{in }\Omega,\\
{\bf u}_{i}^{\alpha}={\boldsymbol\psi}_{\alpha}&\text{on }\partial D_{i},\\
{\bf u}_{i}^{\alpha}=0&\text{on }\partial D_{j}\cup\partial D,\;j\neq i,
\end{cases}\qquad i=1,2,
\end{equation}
and $({\bf u}_0,p_0)$ solves the Navier--Stokes system
\begin{equation}\label{equ_v32D}
\begin{cases}
\mu \Delta{\bf u}_{0}=\nabla p_0+{\bf u}\cdot\nabla{\bf u},\quad\nabla\cdot {\bf u}_{0}=0&\text{in }\Omega,\\
{\bf u}_{0}=0&\text{on }\partial D_{1}\cup\partial D_{2},\\
{\bf u}_{0}={\boldsymbol\varphi}&\text{on }\partial D.
\end{cases}
\end{equation}

Regrouping \eqref{udecom} gives
\begin{equation}\label{nablau_dec}
{\bf u}=\sum\limits_{\alpha=1}^{3}(C_{1}^{\alpha}-C_{2}^{\alpha}){\bf u}_{1}^{\alpha}+{\bf u}_{b}+{\bf u}_{0},\qquad p=\sum\limits_{\alpha=1}^{3}(C_{1}^{\alpha}-C_{2}^{\alpha})p_{1}^{\alpha}+p_{b}+p_{0},
\end{equation}
where
\[
{\bf u}_{b}:=\sum\limits_{\alpha=1}^{3}C_{2}^{\alpha}({\bf u}_{1}^{\alpha}+{\bf u}_{2}^{\alpha}),\qquad p_{b}:=\sum\limits_{\alpha=1}^{3}C_{2}^{\alpha}(p_{1}^{\alpha}+p_{2}^{\alpha}).
\]
Since ${\bf u}_{1}^\alpha+{\bf u}_{2}^\alpha-{\boldsymbol\psi}_\alpha=0$ on $\partial D_1\cup\partial D_2$, the combination ${\bf u}_1^\alpha+{\bf u}_2^\alpha$ carries no singularity in the neck:

\begin{prop}[\cite{DLTZ1}, Proposition 6.1]\label{propub}
Let $({\bf u}_{i}^{\alpha},p_{i}^{\alpha})$ solve \eqref{equ_v12D}. Then, for $m\ge 0$,
\[
\|\nabla^{m+1}({\bf u}_{1}^\alpha+{\bf u}_{2}^\alpha)\|_{L^{\infty}(\Omega_R)}+\|\nabla^{m}(p_{1}^{\alpha}+p_{2}^{\alpha}-(p_{1}^{\alpha}+p_{2}^{\alpha})(z_1,0))\|_{L^{\infty}(\Omega_R)}\leq C,
\]
for some $z_1$ with $|z_1|=R/2$.
\end{prop}

Combined with the uniform coefficient bound from \cite{LZ},
\begin{equation}\label{lemma11}
|C_i^\alpha|\leq C,\quad i=1,2,\;\alpha=1,2,3,
\end{equation}
this gives
\begin{equation}\nn
|\nabla^{m+1}{\bf u}_{b}|+|\nabla^{m}(p_{b}-p_{b}(z_1,0))|\le C\quad\text{in }\Omega_{R},\quad m\ge 0.
\end{equation}
Thus the singularity of ${\bf u}$ in the neck is carried entirely by the profiles ${\bf u}_1^\alpha$ and the remainder ${\bf u}_0$.

The singular behavior of ${\bf u}_1^\alpha$ is captured by explicit auxiliary functions constructed in \cite{DLTZ1}. For $\alpha=1$, set
\begin{equation}\label{v11-form}
{\bf v}_{1}^{1}(x)={\boldsymbol\psi}_{1}\Big(k(x)+\frac{1}{2}\Big)+{\bf F}_1(x)\Big(k(x)^2-\frac{1}{4}\Big),\quad x\in \Omega_{2R},
\end{equation}
where
\[
{\bf F}_1(x)=\begin{pmatrix}
-\frac{3(h_1-h_2)(x_{1})}{\delta(x_1)} \\[2mm]
(h'_1-h'_2)(x_{1})k(x)+\frac12(h'_1+h'_2)(x_1)+3(h_1-h_2)(x_{1})\partial_{x_1}k(x)
\end{pmatrix}.
\]
For $\alpha=2$, set
\begin{equation}\label{v21-form}
{\bf v}_{2}^{1}(x)=\tilde{\bf v}_{2}^{1}(x)+\hat{\bf v}_{2}^{1}(x),\quad \tilde{\bf v}_{2}^{1}(x)={\boldsymbol\psi}_{2}\Big(k(x)+\frac{1}{2}\Big)+ {\bf G}_1\Big(k(x)^2-\frac{1}{4}\Big),
\end{equation}
where
\[
{\bf G}_1(x)=\begin{pmatrix}\frac{6x_1}{\delta(x_1)}\\-2k(x)-6x_1\partial_{x_{1}}k(x)\end{pmatrix}.
\]
For $\alpha=3$, set
\begin{equation}\label{v31-form}
{\bf v}_{3}^{1}(x)={\boldsymbol{\psi}}_{3}\Big(k(x)+\frac{1}{2}\Big)+{\bf H}_1\Big(k(x)^{2}-\frac{1}{4}\Big),
\end{equation}
where
\[
{\bf H}_1:=\begin{pmatrix}
1-\frac{(h_1+h_2)(x_1)+3x_{1}^{2}}{\delta(x_1)}-\frac{3(h_1-h_2)(x_{1})
x_2}{2\delta(x_1)} -5k(x)x_2\\[2mm]
3\delta(x_1)k(x)\partial_{x_1}k(x)x_2+\frac{3(h_1-h_2)(x_{1})}{2}
\partial_{x_1}k(x)x_2+2x_{1}k(x)-(\varepsilon-3x_1^2)\partial_{x_1}k(x)\end{pmatrix}.
\]
These functions satisfy
\[
|\partial_{x_1}^{k}\partial_{x_2}^s({\bf v}_{\alpha}^{1})^{(i)}|\le
C\delta(x_{1})^{\frac{i-1}{2}-\frac{k}{2}-s}\quad(\alpha=1,3),\qquad
|\partial_{x_{1}}^{k}\partial_{x_2}^s({{\bf v}}_2^1)^{(i)}|\le
C\delta(x_1)^{\frac{i-2}{2}-\frac{k}{2}-s},
\]
for $i=1,2$, $k\ge0$, $s\le i+1$. As shown in \cite{DLTZ1}, they capture the singular part of $\nabla{\bf u}_1^\alpha$, and iterating the construction yields corrections of arbitrary order with explicit bounds:

\begin{prop}[\cite{DLTZ1}] \label{proui}
Under the domain assumptions of Theorem \ref{thm:upper}, let $({\bf u}_{1}^{\alpha}, p_{1}^{\alpha})$ solve \eqref{equ_v12D} for $\alpha = 1, 2, 3$. Then, for any integer $m \ge 1$,
\[
\nabla{\bf u}_{1}^{\alpha}=\nabla{\bf v}_{\alpha}^{1}+O(1),\quad \nabla^{m+1}{\bf u}_{1}^{\alpha}=\nabla^{m+1}\sum\limits_{l=1}^{m+1}{\bf v}_{\alpha}^{l}+O(1),\quad \nabla^{m}p_{1}^{\alpha}=\sum\limits_{l=1}^{m+1}\nabla^{m}\bar{p}_{l}^{\alpha}+O(1),
\]
where ${\bf v}_{\alpha}^{l}$ and $\bar{p}_{l}^{\alpha}$, $l\ge 2$, are explicit functions satisfying the following estimates: for $k \ge 0$ and $\alpha = 1, 3$,
\[
|\partial_{x_1}^{k}\partial_{x_2}^{s}({\bf v}_{\alpha}^{l})^{(1)}|
\le C\delta(x_1)^{l-s-\frac{k+2}{2}}\;\;(s\le 2l),\quad \quad\partial_{x_2}^{s}({\bf v}_{\alpha}^{l})^{(1)}=0\;\;(s\ge 2l+1),
\]
\[
|\partial_{x_1}^{k}\partial_{x_2}^{s}({\bf v}_{2}^{l})^{(1)}|\le C
\delta(x_1)^{l-s-\frac{k+1}{2}}\;\;(s\le2l+2),\quad \partial_{x_2}^{s}({\bf v}_{2}^{l})^{(1)}=0\;\;(s\ge2l+3),
\]
and
\[
|\partial_{x_1}^{k}\bar{p}_{l}^{\alpha}|\le C\delta(x_1)^{l-\frac{k+5}{2}},
\quad|\partial_{x_1}^{k}\bar{p}_{l}^{2}|\le C\delta(x_1)^{l-\frac{k+4}{2}}.
\]
\end{prop}

It remains to estimate the coefficient differences $C_1^\alpha-C_2^\alpha$ and the remainder $({\bf u}_0,p_0)$. By \eqref{sto-2}, the coefficients are determined by the stresses of the ${\bf u}_i^\alpha$ and of ${\bf u}_0$; we therefore first bound $\nabla{\bf u}_0$ in terms of $|C_1^2-C_2^2|$, and then close the argument through the resistance matrix. To this end, recombine \eqref{nablau_dec} as
\[
{\bf u}={\bf u}_0+{\bf u}^{\#},\qquad p=p_0+p^{\#},
\]
where
\[
{\bf u}^{\#}:=\sum\limits_{\alpha=1}^{3}(C_{1}^{\alpha}-C_{2}^{\alpha}){\bf u}_{1}^{\alpha}+{\bf u}_{b},\qquad p^{\#}:=\sum\limits_{\alpha=1}^{3}(C_{1}^{\alpha}-C_{2}^{\alpha})p_{1}^{\alpha}+p_{b}.
\]
Then $({\bf u}_0,p_0)$ satisfies
\begin{equation}\label{equ_u00}
\begin{cases}
\mu \Delta{\bf u}_0=\nabla p_0+{\bf u}_0\cdot\nabla{\bf u}_0+{\bf u}_0\cdot\nabla{\bf u}^{\#}+{\bf u}^{\#}\cdot\nabla{\bf u}_0+{\bf u}^{\#}\cdot\nabla{\bf u}^{\#}&\text{in }\Omega_{2R},\\
\nabla\cdot {\bf u}_0=0&\text{in }\Omega_{2R},\\
{\bf u}_0=0&\text{on }\Gamma_{2R}^{\pm}.
\end{cases}
\end{equation}

\begin{prop}\label{propu133D}
Let $({\bf u}_0,p_0)$ solve \eqref{equ_u00}. Then
\[
|\nabla{\bf u}_0(x)|\leq C|C_1^2-C_2^2|\delta(x_1)^{-\frac{1}{2}}+C,\quad x=(x_1,x_2)\in\Omega_{R}.
\]
\end{prop}

\begin{proof}
By Proposition \ref{proui}, $|\nabla{\bf u}_1^i|\leq C\delta(x_1)^{-1}$ for $i=1,3$ and $|\nabla{\bf u}_1^2|\leq C\delta(x_1)^{-3/2}$ in $\Omega_R$. Since ${\bf u}_1^\alpha=0$ on $\partial D_2$, the mean value theorem gives
\begin{equation}\label{zm1}
|{\bf u}_1^i|\leq C\;(i=1,3),\qquad |{\bf u}_1^2|\leq C\delta(x_1)^{-1/2},
\end{equation}
and hence, for $i,j\in\{1,3\}$,
\begin{equation}\label{ys111}
|{\bf u}_1^{i}\cdot\nabla{\bf u}_1^{j}|\le C\delta(x_1)^{-1}.
\end{equation}
For the terms involving ${\bf u}_1^2$ we use the component bounds of the profiles: from \eqref{v11-form}--\eqref{v31-form}, for $i=1,3$,
\begin{equation}\label{u-est-prop3.3}
    |({\bf u}_1^i)^{(1)}|\leq C,\quad |({\bf u}_1^i)^{(2)}|\leq C\delta(x_1)^{1/2},\quad |({\bf u}_1^2)^{(1)}|\leq C\delta(x_1)^{-1/2},\quad |({\bf u}_1^2)^{(2)}|\leq C,
\end{equation}
and, for the gradients,
\[
|\partial_{x_2}({\bf u}_1^i)^{(1)}|\leq C\delta(x_1)^{-1},\quad |\partial_{x_1}({\bf u}_1^i)^{(1)}|,\;|\partial_{x_2}({\bf u}_1^i)^{(2)}|\leq C\delta(x_1)^{-1/2},\quad |\partial_{x_1}({\bf u}_1^i)^{(2)}|\leq C\quad(i=1,3),
\]
\[
|\partial_{x_2}({\bf u}_1^2)^{(1)}|\leq C\delta(x_1)^{-3/2},\quad |\partial_{x_1}({\bf u}_1^2)^{(1)}|,\;|\partial_{x_2}({\bf u}_1^2)^{(2)}|\leq C\delta(x_1)^{-1},\quad |\partial_{x_1}({\bf u}_1^2)^{(2)}|\leq C\delta(x_1)^{-1/2}.
\]
It follows that
\begin{equation}\label{ys2222}
|{\bf u}_1^{2}\cdot\nabla{\bf u}_1^{i}|,\,\,|{\bf u}_1^{i}\cdot\nabla{\bf u}_1^{2}|\le C\delta(x_1)^{-1}, \quad |{\bf u}_1^2\cdot\nabla{\bf u}_1^2|\le C\delta(x_1)^{-\frac{3}{2}}.
\end{equation}
Since ${\bf u}^{\#}=\sum\limits_{\alpha=1}^{3}(C_{1}^{\alpha}-C_{2}^{\alpha}){\bf u}_{1}^{\alpha}+{\bf u}_{b}$, Proposition \ref{propub}, \eqref{lemma11}, \eqref{ys111}, \eqref{u-est-prop3.3}, and \eqref{ys2222} give
\begin{align*}
|{\bf u}^{\#}|\le C\delta(x_1)^{-\frac12},\quad |{\bf u}^{\#}\cdot\nabla{\bf u}^{\#}|
\le C|C_1^2-C_2^2|\delta(x_1)^{-\frac{3}{2}}+C\delta(x_1)^{-1}.
\end{align*}
Applying Proposition \ref{keyprop2} to the two terms of the forcing separately yields the claim.
\end{proof}

We now turn to the coefficients. Substituting \eqref{udecom} into \eqref{sto-2} gives the linear system
\begin{equation}\label{systemC}
\begin{cases}
\sum\limits_{\alpha=1}^{3}C_{1}^{\alpha}a_{11}^{\alpha\beta}+\sum\limits_{\alpha=1}^{3}C_{2}^{\alpha}a_{21}^{\alpha\beta}-b_{1}^{\beta}=0,\\[2mm]
\sum\limits_{\alpha=1}^{3}C_{1}^{\alpha}a_{12}^{\alpha\beta}+\sum\limits_{\alpha=1}^{3}C_{2}^{\alpha}a_{22}^{\alpha\beta}-b_{2}^{\beta}=0,
\end{cases}\qquad \beta=1,2,3,
\end{equation}
where
\[
a_{ij}^{\alpha\beta}=-\int_{\partial D_j}{\boldsymbol\psi}_\beta\cdot\sigma[{\bf u}_{i}^\alpha,p_{i}^{\alpha}]\nu,\qquad b_{j}^{\beta}=\int_{\partial D_j}{\boldsymbol\psi}_\beta\cdot\sigma[{\bf u}_{0},p_{0}]\nu.
\]
Integration by parts gives
\[
a_{ij}^{\alpha\beta}=\int_{\Omega}2\mu e({\bf u}_{i}^{\alpha}):e({\bf u}_{j}^{\beta})\,dx,\qquad b_{j}^{\beta}=-\int_{\Omega}2\mu e({\bf u}_{0}):e({\bf u}_{j}^\beta)\,dx-\int_{\Omega}{\bf u}\cdot\nabla{\bf u}\cdot{\bf u}_j^\beta\,dx.
\]

The entries $a_{ij}^{\alpha\beta}$ were estimated in \cite{LX1}.

\begin{lemma}[\cite{LX1}]\label{lema112d}
In dimension two,
\begin{align*}
\frac{1}{C\sqrt{\varepsilon}}&\le a_{11}^{11}\le \frac{C}{\sqrt{\varepsilon}},\qquad
\frac{1}{C\varepsilon^{3/2}}\le a_{11}^{22}\le \frac{C}{\varepsilon^{3/2}},\qquad
\frac{1}{C\sqrt{\varepsilon}}\le a_{11}^{33}\le \frac{C}{\sqrt{\varepsilon}},\\
|a_{11}^{12}|,\;|a_{11}^{23}|&\le C|\log\varepsilon|,\quad |a_{11}^{13}|\le C,\quad |a_{11}^{\alpha\beta}+a_{21}^{\alpha\beta}|\le C,\quad \alpha,\beta=1,2,3,\;\alpha\neq\beta.
\end{align*}
\end{lemma}

To control $b_j^\beta$ we estimate the trilinear form
\[
{\bf T}({\bf u},{\bf v},{\bf w})=\int_{\Omega}{\bf u}\cdot\nabla{\bf v}\cdot{\bf w}.
\]
We will use the following calculus lemma.

\begin{lemma}[\cite{HLLZ}, Lemma 4.3]\label{lem3.5}
Let $f\in L^1(\Omega_R)$ satisfy $|f(x)|\le C\delta(x_1)^{-p}$ with $p>1$. Then
\[
\int_{\Omega_R}|f|\le C
\begin{cases}
1, & p<\frac32,\\
|\ln\varepsilon|, & p=\frac32,\\
\varepsilon^{\frac32-p}, & p>\frac32.
\end{cases}
\]
\end{lemma}

\begin{prop}\label{tri}
We have
\[
|{\bf T}({\bf u}, {\bf u}, {\bf u}_1^\beta)| \leq C|C_1^2-C_2^2|\varepsilon^{-\frac{1}{2}}+C,\;\beta = 1, 3,\qquad
|{\bf T}({\bf u}, {\bf u}, {\bf u}_1^2)| \leq C|C_1^2-C_2^2|\varepsilon^{-1}+C.
\]
\end{prop}

\begin{proof}
By Propositions \ref{propub} and \ref{propu133D}, \eqref{lemma11}, and the mean value theorem,
\[
|\nabla {\bf u}_b|+|{\bf u}_b|\le C,\quad|\nabla {\bf u}_0|\le C\delta(x_1)^{-1/2},\quad|{\bf u}_0|\le C\delta(x_1)^{1/2}.
\]
Combining these bounds with \eqref{zm1} gives
\[
|{\bf u}|=\Big|\sum\limits_{\alpha=1}^3(C_1^\alpha-C_2^\alpha){\bf u}_1^\alpha+{\bf u}_b+{\bf u}_0\Big|
\le C|C_1^2-C_2^2|\delta(x_1)^{-1/2}+C,
\]
and similarly
\[
|\nabla{\bf u}|\le C|C_1^2-C_2^2|\delta(x_1)^{-3/2}+C\delta(x_1)^{-1},
\]
so that
\[
|{\bf u}\cdot\nabla{\bf u}|\le C|C_1^2-C_2^2|\delta(x_1)^{-2}+C\delta(x_1)^{-1}.
\]
For $\beta\in\{1,3\}$, Lemma \ref{lem3.5} and \eqref{zm1} then give
\[
\Big|\int_{\Omega}{\bf u}\cdot\nabla{\bf u}\cdot{\bf u}_1^\beta\Big|\le C|C_1^2-C_2^2|\varepsilon^{-1/2}+C.
\]
For $\beta=2$, The contribution of order $\delta(x_1)^{-3/2}$ in ${\bf u}\cdot\nabla{\bf u}\cdot{\bf u}_1^2$ is generated by
\[
\partial_{x_2}\big(({\bf v}_1^1)^{(1)}+({\bf v}_3^1)^{(1)}\big)
\,({\bf v}_2^1)^{(1)}.
\]
By the explicit formulas \eqref{v11-form}, \eqref{v21-form}, and
\eqref{v31-form}, this term is odd in $x_1$. Therefore
\begin{align*}
\Big|\int_{\Omega}{\bf u}\cdot\nabla{\bf u}\cdot{\bf u}_1^2\,\Big|&\le C\int_{\Omega_R}\Big(|C_1^2-C_2^2|\delta(x_1)^{-5/2}+\delta(x_1)^{-1}\Big)+C\\
&\le C|C_1^2-C_2^2|\varepsilon^{-1}+C.
\end{align*}
This proves the desired estimates.
\end{proof}

\begin{lemma}\label{c1-c2}
In dimension two,
\[
|b_1^\beta|\le C,\quad\beta=1,2,3,
\]
and
\[
|C_1^1 - C_2^1| \leq C \sqrt{\varepsilon}, \quad
|C_1^2 - C_2^2| \leq C \varepsilon^{3/2}, \quad
|C_1^3 - C_2^3| \leq C \sqrt{\varepsilon}.
\]
\end{lemma}
\begin{proof}
By Propositions \ref{proui}, \ref{propu133D}, and \ref{tri}, for $\beta = 1,3$,
\begin{align}\label{c1c2-1}
|b_{1}^{\beta}|&\le C+C\int_{\Omega_R} |\nabla{\bf u}_0||\nabla{\bf u}_1^{\beta}|\,dx+\Big|\int_{\Omega}{\bf u}\cdot\nabla{\bf u}\cdot{\bf u}_1^\beta\,dx\Big|
\le C|C_1^2-C_2^2|\varepsilon^{-\frac{1}{2}}+C,
\end{align}
and similarly
\begin{equation}\label{c1c2-2}
|b_1^2|\le C|C_1^2-C_2^2|\varepsilon^{-1}+C.
\end{equation}
To estimate the differences $|C_1^\alpha-C_2^\alpha|$, consider the three equations of \eqref{systemC} with $j=1$, written as
\[
a_{11}(C_1 - C_2) = f := b_1 - (a_{11} + a_{21})C_2,
\]
where
\[
a_{ij} := (a_{ij}^{\alpha\beta})_{\alpha,\beta=1}^3,\quad
C_i := (C_i^1, C_i^2, C_i^3)^\mathrm{T},\quad
b_1 := (b_1^1, b_1^2, b_1^3)^\mathrm{T}.
\]
Being the Gram matrix of the linearly independent strain fields $e({\bf u}_1^\alpha)$, $\alpha=1,2,3$, the matrix $a_{11}$ is positive definite, and Lemma \ref{lema112d} gives $(\det a_{11})^{-1}\le C\varepsilon^{5/2}$. We first estimate $|C_1^2-C_2^2|$. By Cramer's rule and Lemma \ref{lema112d},
\begin{align*}
|C_1^2 - C_2^2|
&= \Big| \frac{1}{\det a_{11}} \Big(
f^1 \begin{vmatrix} a_{11}^{12} & a_{11}^{32} \\a_{11}^{13} & a_{11}^{33} \end{vmatrix}
- f^2 \begin{vmatrix} a_{11}^{11} & a_{11}^{31} \\a_{11}^{13} & a_{11}^{33} \end{vmatrix}
+ f^3 \begin{vmatrix} a_{11}^{11} & a_{11}^{31} \\a_{11}^{12} & a_{11}^{32} \end{vmatrix}
\Big) \Big| \\
&\leq C \varepsilon^{5/2} \big(( |f^1|+ |f^3|)\varepsilon^{-\frac{1}{2}}|\ln\varepsilon| + |f^2|\varepsilon^{-1}\big) \leq C|C_1^2-C_2^2|\varepsilon^{\frac{1}{2}}+C\varepsilon^{\frac{3}{2}}.
\end{align*}
Choosing $\varepsilon>0$ so small that $C\varepsilon^{1/2}\le \frac12$, we absorb the first term and obtain
\begin{equation}\label{c1c2-4}
|C_1^2 - C_2^2|\le C\varepsilon^{\frac{3}{2}}.
\end{equation}
Substituting \eqref{c1c2-4} into \eqref{c1c2-1} and \eqref{c1c2-2} gives
\[
|b_1^\beta|\le C,\quad \beta=1,2,3.
\]
Applying Cramer's rule to the first component and using this bound together with Lemma \ref{lema112d},
\begin{align*}
|C_1^1 - C_2^1|
&= \Big| \frac{1}{\det a_{11}} \Big(
f^1 \begin{vmatrix} a_{11}^{22} & a_{11}^{23} \\a_{11}^{32} & a_{11}^{33} \end{vmatrix}
- f^2 \begin{vmatrix} a_{11}^{12} & a_{11}^{13} \\a_{11}^{32} & a_{11}^{33} \end{vmatrix}
+ f^3 \begin{vmatrix} a_{11}^{12} & a_{11}^{13} \\a_{11}^{22} & a_{11}^{23} \end{vmatrix}
\Big) \Big| \\
&\leq C \varepsilon^{5/2} \big( \varepsilon^{-2}+\varepsilon^{-\frac{1}{2}}|\ln\varepsilon|^2 +\varepsilon^{-\frac{3}{2}}\big) \leq C \sqrt{\varepsilon}.
\end{align*}
Similarly, $|C_1^3 - C_2^3|\leq C \sqrt{\varepsilon}$.
\end{proof}

In particular, substituting \eqref{c1c2-4} back into Proposition \ref{propu133D} shows that $|\nabla{\bf u}_0|\le C$ in $\Omega_R$: at the level of first derivatives, the nonlinear remainder is regular. Its higher-order behavior is the subject of Section \ref{sec:4}.

\section{Higher-order estimates for the nonlinear remainder}\label{sec:4}

This section establishes the higher-order derivative bounds for the nonlinear remainder $({\bf u}_0,p_0)$ (Theorem \ref{u0}). The difficulty is that the forcing in \eqref{equ_u00} contains the unknown ${\bf u}_0$ itself, so that the polynomial recursion of the linear theory does not close. We close it by an iterative comparison scheme built on two structural conditions for polynomial vector fields: Condition S, obeyed by the Stokes corrections, and the weaker Condition T, obeyed by the nonlinear forcings they generate. Two facts make the recursion work: quadratic interactions map S into T (Lemma \ref{st2}), and every Stokes solution with T-forcing admits polynomial approximations of arbitrary order satisfying S (Corollary \ref{st101}). At each stage we compare the solution with the solution of the Stokes system carrying the same forcing---rather than subtracting auxiliary profiles as in the linear theory---so that the error gains one power of the gap width while the polynomial structure is restored for the next stage; the non-polynomial remainders are controlled by Proposition \ref{keyprop2}. Applied to an auxiliary problem in which the background field ${\bf u}^{\#}$ is replaced by its polynomial approximation, and then transferred back to $({\bf u}_0,p_0)$, the scheme yields Theorem \ref{u0}.

\begin{theorem}\label{u0}
Under the assumptions of Theorem \ref{thm:upper}, let $(\mathbf{u}_0,p_0)$ be the solution of \eqref{equ_u00}. Then, for all sufficiently small $\varepsilon>0$,
\[
|\nabla^{m}{\bf u}_0(x)|+|\nabla^{m-1}p_0(x)|\le C
\begin{cases}
\delta(x_1)^{\frac{3}{2}-m},& m=2,3,4,\\
\delta(x_1)^{-\frac{m+1}{2}},&m\ge 5,
\end{cases}
\qquad x\in\Omega_R.
\]
\end{theorem}

The iteration is organized by means of two classes of polynomial vector fields. For $\beta\in\mathbb{R}$ and $l\in\mathbb{N}$, we denote by $P_l^\beta(x_2)$ a polynomial of degree $l$ in $x_2$ whose coefficient of $x_2^i$ is of order $\delta(x_1)^{\beta-i}$. For a vector field of the form $\mathbf{V}=\big(\sum\limits_{i=1}^s P_{l_i}^{\beta_i},\,\sum\limits_{i=1}^s P_{l_i+1}^{\beta_i+1/2}\big)^{\mathrm{T}}$, we introduce the structural conditions
\[
\text{Condition S:} \quad \beta_i - \frac{l_i}{2} \ge -\frac12 \quad \text{for all } i,
\qquad
\text{Condition T:} \quad \beta_i - \frac{l_i}{2} \ge -\frac32 \quad \text{for all } i.
\]
Condition S will be satisfied by the polynomial Stokes corrections, and Condition T by the nonlinear forcing terms they generate.

The next two lemmas record the algebraic content of the iteration.

\begin{lemma}\label{st1.5}
Let $({\bf u},p)$ solve \eqref{w1} with forcing ${\bf f}=\big(\sum\limits_{i=1}^sP_{l_i}^{\beta_i},\, \sum\limits_{i=1}^sP_{l_i+1}^{\beta_i+1/2}\big)^{\mathrm{T}}$ satisfying Condition T. Then
\[
|\nabla {\bf u}(x)|\le C\delta(x_1)^{-1},\qquad
|\nabla^m {\bf u}(x)|+|\nabla^{m-1}p(x)|\le C\delta(x_1)^{-\frac{m+1}{2}},\quad m\ge 2,
\qquad x\in\Omega_R.
\]
\end{lemma}

\begin{proof}
By linearity we may assume $s=1$ and drop the subscript $i$. By Proposition~\ref{propstoke}, for every $m\ge1$,
\[
|\nabla^m{\bf u}|
\le C
\begin{cases}
\delta(x_1)^{\beta-m+2}, & 1\le m\le l+2,\\
\delta(x_1)^{\beta+1-\frac{m}{2}-\frac{l}{2}}, & m\ge l+3.
\end{cases}
\]
In the first case, the desired bound $|\nabla^m{\bf u}|\le C\delta(x_1)^{-\frac{m+1}{2}}$ is equivalent to $\beta-\frac{m}{2}\ge-\frac52$; since the left-hand side decreases with $m$, it suffices to check it at $m=l+2$, where it reads $\beta-\frac{l}{2}\ge-\frac32$. In the second case, the bound is directly equivalent to $\beta-\frac{l}{2}\ge-\frac32$. Both are exactly Condition T. The pressure estimate follows from Proposition \ref{propstoke} in the same way.
\end{proof}

\begin{lemma}\label{st2}
Let $\mathbf{V}_1$ and $\mathbf{V}_2$ be polynomial vector fields of the form
\[
\mathbf{V}_1=
\begin{pmatrix}
\sum\limits_{i=1}^s P_{l_i}^{\beta_i}~~~\\
\sum\limits_{i=1}^s P_{l_i+1}^{\beta_i+\frac12}
\end{pmatrix},
\qquad
\mathbf{V}_2=
\begin{pmatrix}
\sum\limits_{j=1}^t P_{m_j}^{\gamma_j}~~\\
\sum\limits_{j=1}^t P_{m_j+1}^{\gamma_j+\frac12}
\end{pmatrix}.
\]
If both $\mathbf{V}_1$ and $\mathbf{V}_2$ satisfy Condition S, then $\mathbf{V}_1\cdot\nabla\mathbf{V}_2$ satisfies Condition T.
\end{lemma}

\begin{proof}
By the definition of $P_l^\beta$, differentiating in $x_1$ lowers the exponent $\beta$ by $\frac12$, while differentiating in $x_2$ lowers both the degree and the exponent by $1$. Hence
\[\nabla{\bf V}_2=
\begin{pmatrix}
\sum\limits_{j=1}^t P_{m_j}^{\gamma_j-\frac12}&\sum\limits_{j=1}^t P_{m_j-1}^{\gamma_j-1}\\
\sum\limits_{j=1}^t P_{m_j+1}^{\gamma_j}&\sum\limits_{j=1}^t P_{m_j}^{\gamma_j-\frac12}
\end{pmatrix},
\qquad
{\bf V}_1\cdot\nabla{\bf V}_2=
\begin{pmatrix}
\sum\limits_{i=1}^s\sum\limits_{j=1}^tP_{l_i+m_j}^{\beta_i+\gamma_j-\frac12}\\
\sum\limits_{i=1}^s\sum\limits_{j=1}^tP_{l_i+m_j+1}^{\beta_i+\gamma_j}
\end{pmatrix}.
\]
Since ${\bf V}_1$ and ${\bf V}_2$ satisfy Condition S, for every $i$ and $j$,
\[
\Big(\beta_i+\gamma_j-\frac12\Big)-\frac{l_i+m_j}{2}=
\Big(\beta_i-\frac{l_i}{2}\Big)+\Big(\gamma_j-\frac{m_j}{2}\Big)-\frac12\ge-\frac32,
\]
which is exactly Condition T for ${\bf V}_1\cdot\nabla{\bf V}_2$.
\end{proof}

Repeated application of the construction in the proof of Proposition \ref{propstoke} gives the following approximation result.

\begin{corollary}\label{st101}
Let $({\bf u},p)$ be the solution of \eqref{w1} with forcing term ${\bf f}=\big(P_l^\beta(x_2),\,P_{l+1}^{\beta+1/2}(x_2)\big)^{\mathrm{T}}$ satisfying Condition T. Then, for every integer $s\ge1$, there exists a polynomial vector field
\[
{\bf v}^s=
\begin{pmatrix}
\sum\limits_{i=1}^s P_{l+2i}^{\beta+1+i}\\
\sum\limits_{i=1}^s P_{l+2i+1}^{\beta+\frac32+i}
\end{pmatrix}
\]
satisfying Condition S such that
\[
\big|\nabla^k({\bf u}-{\bf v}^s)\big|\le
C\delta(x_1)^{\beta+2+s-k},\quad k=0,1,2,\ldots,s.
\]
\end{corollary}

We now turn to the nonlinear remainder $({\bf u}_0,p_0)$. Since the forcing in \eqref{equ_u00} involves the non-polynomial background field ${\bf u}^{\#}$, we first replace it by a polynomial approximation. For a fixed integer $s\ge1$, set
\[
{\bf v}^{\#}=\sum\limits_{\alpha=1}^{3}(C_1^{\alpha}-C_2^{\alpha}){\bf v}_\alpha^{\# s}+{\bf v}_b, \qquad {\bf v}_\alpha^{\# s}=\sum\limits_{j=1}^s{\bf v}_\alpha^j,\quad \alpha=1,2,3,
\]
where ${\bf v}_b=\sum\limits_{\alpha=1}^3C_2^\alpha\boldsymbol{\psi}_\alpha$ and the ${\bf v}_\alpha^j$ are the explicit profiles from Proposition \ref{proui}. Let $({\bf v}_0,\check p_0)$ solve the auxiliary problem
\begin{equation}\label{equ_v00}
\begin{cases}
\mu\Delta{\bf v}_0=\nabla\check p_0+{\bf v}_0\cdot\nabla{\bf v}_0+{\bf v}_0\cdot\nabla{\bf v}^{\#}+{\bf v}^{\#}\cdot\nabla{\bf v}_0+{\bf v}^{\#}\cdot\nabla{\bf v}^{\#}& \text{in } \Omega_{2R},\\
\nabla\cdot{\bf v}_0=0& \text{in } \Omega_{2R},\\
{\bf v}_0=0& \text{on } \Gamma_{2R}^{\pm}.
\end{cases}
\end{equation}
We first derive higher-order estimates for $({\bf v}_0,\check p_0)$ and then transfer them to $({\bf u}_0,p_0)$ by choosing $s$ sufficiently large.

\begin{proof}[Proof of Theorem \ref{u0}]
We proceed in five steps. Step 1 collects the properties of the polynomial background field ${\bf v}^{\#}$ and records a first bound for $({\bf v}_0,\check p_0)$. Step 2 carries out the first comparison with a Stokes problem and introduces the polynomial approximation of the correction. Step 3 iterates the construction by induction, Step 4 assembles the estimates for $({\bf v}_0,\check p_0)$, and Step 5 transfers them to $({\bf u}_0,p_0)$.

\medskip
\noindent \textbf{Step 1: Estimates for $\mathbf{v}^{\#}$}. By Proposition \ref{proui},
\[{\bf v}_1^{\# s}=
\begin{pmatrix}
\sum\limits_{i=1}^s P_{2i}^{i-1}\\
\sum\limits_{i=1}^s P_{2i+1}^{i-\frac12}
\end{pmatrix},\qquad {\bf v}_2^{\# s}=
\begin{pmatrix}
\sum\limits_{i=1}^{s+1}P_{2i}^{i-\frac32}\\
\sum\limits_{i=1}^{s+1}P_{2i+1}^{i-1}
\end{pmatrix},
\]
and ${\bf v}_3^{\# s}$ has the same structure as ${\bf v}_1^{\# s}$. Here and below, such equalities are understood at the level of the degrees and $\delta(x_1)$-orders of the constituent polynomials, not as pointwise identities. Using the coefficient estimates of Lemma \ref{c1-c2}, we obtain
\[
\mathbf{v}^{\#}=
\begin{pmatrix}
\sum\limits_{i=1}^s\big(P_{2i}^{i-\frac12}+P_{2i}^{i}\big)+P_{2s+2}^{s+1}\\
\sum\limits_{i=1}^s\big(P_{2i+1}^{i}+P_{2i+1}^{i+\frac12}\big)+P_{2s+3}^{s+\frac32}
\end{pmatrix}+{\bf v}_b.
\]
This representation shows that $\mathbf{v}^{\#}$ satisfies Condition S and that
\begin{equation}\label{est-vjing}
|{\bf v}^{\#}|\le C,\qquad |\nabla^k{\bf v}^{\#}|\le C\delta(x_1)^{-\frac12-k},\quad k\ge0.
\end{equation}
In particular,
\[
|{\bf v}^{\#}\cdot\nabla{\bf v}^{\#}|\le C\delta(x_1)^{-\frac12},
\]
and Lemma~\ref{st2} implies that ${\bf v}^{\#}\cdot\nabla{\bf v}^{\#}$ satisfies Condition T. Applying Proposition \ref{keyprop2} to \eqref{equ_v00} with $\tilde{\bf v}={\bf v}^{\#}$, we obtain
\begin{equation}\label{esti-hio-step1}
|\nabla^m{\bf v}_{0}(x)|+|\nabla^{m-1}\check p_0(x)|\le C\delta(x_1)^{\frac{3}{2}-m},\quad x\in\Omega_R,\quad m\ge 2.
\end{equation}
We now improve this bound for $m\ge5$.

\medskip
\noindent\textbf{Step 2: The first comparison.} As announced above, we compare \eqref{equ_v00} with the Stokes problem carrying the same leading forcing:
\begin{equation}\label{equ_v001}
	\begin{cases}
\mu \Delta{\bf v}_{(1)}=\nabla p_{(1)}+{\bf v}^{\#}\cdot\nabla{\bf v}^{\#}&\mathrm{in}~\Omega_{2R},\\
\nabla\cdot {\bf v}_{(1)}=0&\mathrm{in}~\Omega_{2R},\\
{\bf v}_{(1)}=0~&\mathrm{on}~ \Gamma_{2R}^{\pm}.
	\end{cases}
\end{equation}
Since ${\bf v}^{\#}\cdot\nabla {\bf v}^{\#}$ satisfies Condition T and $|{\bf v}^{\#}\cdot\nabla {\bf v}^{\#}|\le C\delta(x_1)^{-1/2}$, Proposition \ref{prop3.3}, Lemma \ref{st1.5}, and the mean value theorem give
\begin{equation}\label{est-v_1}
|{\bf v}_{(1)}|\le C\delta(x_1)^{\frac{3}{2}},\quad |\nabla{\bf v}_{(1)}|\le C\delta(x_1)^{\frac{1}{2}},\quad |\nabla^m{\bf v}_{(1)}|+|\nabla^{m-1}p_{(1)}|\le C
\delta(x_1)^{-\frac{m+1}{2}},\quad  m\ge 4.
\end{equation}
Moreover, by Corollary \ref{st101}, for every $s_1\ge1$ there exists a polynomial vector field ${\bf v}_{(1)}^{s_1}$ satisfying Condition S such that
\begin{equation}\label{v1-approx-high}
    |\nabla^k({\bf v}_{(1)}-{\bf v}_{(1)}^{s_1})|
    \le C\delta(x_1)^{\frac{3}{2}+s_1-k},\quad k=0,1,\ldots,s_1.
\end{equation}
Set $\mathbf{w}_{(1)}={\bf v}_0-{\bf v}_{(1)}$ and $q_{(1)}=\check{p}_0-p_{(1)}$. Subtracting \eqref{equ_v001} from \eqref{equ_v00}, we find that $(\mathbf{w}_{(1)}, q_{(1)})$ solves
\begin{equation}\label{equ-bfw_1}
\begin{cases}
\begin{aligned}
\mu \Delta{\bf w}_{(1)} &= \nabla q_{(1)} +{\bf w}_{(1)} \cdot \nabla{\bf w}_{(1)} +{\bf w}_{(1)} \cdot (\nabla{\bf v}_{(1)} + \nabla{\bf v}^{\#})\\
&\qquad + (\mathbf{v}_{(1)} +{\bf v}^{\#}) \cdot \nabla{\bf w}_{(1)} +\mathbf{f}_{(1)} &\quad&\text{in } \Omega_{2R}, \\
\nabla \cdot{\bf w}_{(1)} &= 0 &&\text{in } \Omega_{2R}, \\
\mathbf{w}_{(1)} &= 0 &&\text{on } \Gamma_{2R}^{\pm},
\end{aligned}
\end{cases}
\end{equation}
where
$${\bf f}_{(1)}={\bf v}_{(1)}\cdot\nabla{\bf v}_{(1)}+{\bf v}_{(1)}\cdot\nabla{\bf v}^{\#}+{\bf v}^{\#}\cdot\nabla{\bf v}_{(1)}.$$
By \eqref{est-vjing} and \eqref{est-v_1}, the new forcing has gained one power of the gap width:
\(|{\bf f}_{(1)}|\le C\delta(x_1)^{\frac12}.\)
Proposition \ref{keyprop2} then gives
\begin{equation}\nn
|\nabla^m{\bf w}_{(1)}|+|\nabla^{m-1}q_{(1)}|\le C\delta(x_1)^{\frac{5}{2}-m},\quad m\ge 2,
\end{equation}
and, together with \eqref{est-v_1},
\begin{equation}\nn
    |\nabla^m{\bf v}_{0}|+|\nabla^{m-1}\check p_0|\le C\delta(x_1)^{-\frac{m+1}{2}} +C\delta(x_1)^{\frac{5}{2}-m},\quad m\ge 4.
\end{equation}
Compared with \eqref{esti-hio-step1}, this already improves the bound for $m=5$; iterating the construction improves it successively for every $m$.

The forcing ${\bf f}_{(1)}$, however, involves ${\bf v}_{(1)}$, which is not polynomial, so the next comparison cannot be carried out directly. We therefore replace ${\bf v}_{(1)}$ by its polynomial approximation ${\bf v}_{(1)}^{s_1}$ and denote by $({\bf w}_{(1)}^{s_1},q_{(1)}^{s_1})$ the solution of the system obtained from \eqref{equ-bfw_1} by this replacement; its forcing is
$${\bf f}_{(1)}^{s_1}={\bf v}_{(1)}^{s_1}\cdot\nabla{\bf v}_{(1)}^{s_1}+{\bf v}_{(1)}^{s_1}\cdot\nabla{\bf v}^{\#}+{\bf v}^{\#}\cdot\nabla{\bf v}_{(1)}^{s_1},\qquad |{\bf f}_{(1)}^{s_1}|\le C\delta(x_1)^{\frac12}.$$
The difference
\[
{\bf w}_{(1)}^{er}:={\bf w}_{(1)}-{\bf w}_{(1)}^{s_1},\quad q_{(1)}^{er}:=q_{(1)}-q_{(1)}^{s_1},\quad{\bf v}_{(1)}^{er}:={\bf v}_{(1)}-{\bf v}_{(1)}^{s_1}
\]
solves
\[
\begin{cases}
\mu\Delta{\bf w}_{(1)}^{er}=\nabla q_{(1)}^{er}+{\bf w}_{(1)}^{er}\cdot\nabla{\bf w}_{(1)}^{er}+\widetilde{\bf V}_{(1)}\cdot\nabla{\bf w}_{(1)}^{er}+{\bf w}_{(1)}^{er}\cdot\nabla\widetilde{\bf V}_{(1)}+{\bf f}_{(1)}^{er}&\text{in } \Omega_{2R},\\
\nabla\cdot{\bf w}_{(1)}^{er}=0&\text{in }\Omega_{2R},\\
{\bf w}_{(1)}^{er}=0&\text{on }\Gamma_{2R}^{\pm},
\end{cases}
\]
where $\widetilde{\bf V}_{(1)}={\bf w}_{(1)}^{s_1}+{\bf v}_{(1)}+{\bf v}^{\#}$ and ${\bf f}_{(1)}^{er}={\bf w}_{(1)}^{s_1}\cdot\nabla{\bf v}_{(1)}^{er}+{\bf v}_{(1)}^{er}\cdot\nabla{\bf w}_{(1)}^{s_1}+{\bf f}_{(1)}-{\bf f}_{(1)}^{s_1}$. For any fixed $m\ge2$, choosing $s_1$ sufficiently large in \eqref{v1-approx-high} gives
\[
|\nabla^k{\bf f}_{(1)}^{er}|\le C\delta(x_1)^{m-2-k},\quad 0\le k\le m-1,\qquad |\nabla^k\widetilde{\bf V}_{(1)}|\le C\delta(x_1)^{-\frac12-k},
\]
and Proposition \ref{keyprop2} with $l=m-2$ yields
\[
|\nabla^m({\bf w}_{(1)}-{\bf w}_{(1)}^{s_1})|+|\nabla^{m-1}(q_{(1)}-q_{(1)}^{s_1})|\le C,\quad m\ge 2.
\]
Since ${\bf v}_{(1)}^{s_1}$ and ${\bf v}^{\#}$ satisfy Condition S, Lemma \ref{st2} shows that ${\bf f}_{(1)}^{s_1}$ satisfies Condition T. It therefore suffices to continue the iteration with ${\bf w}_{(1)}^{s_1}$.

\medskip
\noindent\textbf{Step 3. Iteration.}
We prove by induction that for every integer $n\ge1$ there exist $s_n\ge1$ and a polynomial vector field ${\bf v}_{(n)}^{s_{n}}$ satisfying Condition S, such that
\begin{equation}\label{induction-fn1}
    |{\bf v}_{(n)}^{s_{n}}|\le C\delta(x_1)^{\frac{2n+1}{2}}, \qquad |\nabla{\bf v}_{(n)}^{s_{n}}|\le C\delta(x_1)^{\frac{2n-1}{2}},
\end{equation}
and such that the forcing term ${\bf f}_{(n)}^{s_n}$ defined below satisfies Condition T together with
\begin{equation}\nn
|{\bf f}_{(n)}^{s_n}|\le C\delta(x_1)^{\frac{2n-1}{2}}.
\end{equation}
The case $n=1$ was established in Step 2. Assume the statement for $n-1$, and let $({\bf v}_{(n)},p_{(n)})$ solve
\begin{equation}\nonumber
\begin{cases}
\mu\Delta {\bf v}_{(n)}=\nabla p_{(n)}+{\bf f}_{(n-1)}^{s_{n-1}}&\text{in }\Omega_{2R},\\
\nabla\cdot {\bf v}_{(n)}=0&\text{in }\Omega_{2R},\\
{\bf v}_{(n)}=0&\text{on }\Gamma_{2R}^{\pm}.
\end{cases}
\end{equation}
By Proposition \ref{prop3.3} and Lemma \ref{st1.5},
\begin{equation}\label{est-vn-sint}
|{\bf v}_{(n)}|\leq C\delta(x_1)^{\frac{2n+1}{2}},\quad |\nabla{\bf v}_{(n)}|\leq C\delta(x_1)^{\frac{2n-1}{2}},\quad |\nabla^m {\bf v}_{(n)}|+|\nabla^{m-1}p_{(n)}|\le
C\delta(x_1)^{-\frac{m+1}{2}},\quad m\ge2.
\end{equation}
Set $\mathbf{w}_{(n)}={\bf w}_{(n-1)}^{s_{n-1}}-{\bf v}_{(n)}$ and $ q_{(n)}=q_{(n-1)}^{s_{n-1}}-p_{(n)}$. Then $({\bf w}_{(n)}, q_{(n)})$ solves
\begin{equation}\nonumber
\begin{cases}
\begin{aligned}
\mu \Delta{\bf w}_{(n)} &= \nabla q_{(n)}+{\bf w}_{(n)} \cdot \nabla{\bf w}_{(n)} +{\bf w}_{(n)} \cdot \Big(\nabla{\bf v}_{(n)}+\sum\limits_{i=1}^{n-1}\nabla{\bf v}_{(i)}^{s_{i}} + \nabla{\bf v}^{\#}\Big)\\
&\qquad+\Big(\mathbf{v}_{(n)}+\sum\limits_{i=1}^{n-1}{\bf v}_{(i)}^{s_{i}}+\mathbf{v}^{\#}\Big) \cdot \nabla{\bf w}_{(n)} +\mathbf{f}_{(n)} &\quad&\text{in } \Omega_{2R}, \\
\nabla \cdot{\bf w}_{(n)} &= 0 &&\text{in } \Omega_{2R}, \\
\mathbf{w}_{(n)} &= 0 &&\text{on }  \Gamma_{2R}^{\pm},
\end{aligned}
\end{cases}
\end{equation}
where
$${\bf f}_{(n)}={\bf v}_{(n)}\cdot\nabla{\bf v}_{(n)}+{\bf v}_{(n)}\cdot\Big(\sum\limits_{i=1}^{n-1}\nabla{\bf v}_{(i)}^{s_{i}}+\nabla{\bf v}^{\#}\Big)+\Big(\sum\limits_{i=1}^{n-1}{\bf v}_{(i)}^{s_i}+{\bf v}^{\#}\Big)\cdot\nabla{\bf v}_{(n)}.$$
By \eqref{est-vjing} and \eqref{est-vn-sint},
\begin{equation}\label{ys-step4}
|{\bf f}_{(n)}|\le C\delta(x_1)^{\frac{2n-1}{2}}.
\end{equation}
Since ${\bf f}_{(n-1)}^{s_{n-1}}$ satisfies Condition T, Corollary~\ref{st101} with $s_n$ sufficiently large yields a polynomial vector field ${\bf v}_{(n)}^{s_n}$ satisfying Condition S such that
\[|\nabla^k({\bf v}_{(n)}-{\bf v}_{(n)}^{s_n})|
    \le C\delta(x_1)^{\frac{2n+1}{2}+s_n-k},\quad k=0,1,\ldots,s_n,\]
which, combined with \eqref{est-vn-sint}, gives \eqref{induction-fn1}. Let $({\bf w}_{(n)}^{s_n},q_{(n)}^{s_n})$ be the solution of the system obtained from the one for $({\bf w}_{(n)},q_{(n)})$ by replacing ${\bf v}_{(n)}$ with ${\bf v}_{(n)}^{s_n}$, and let ${\bf f}_{(n)}^{s_n}$ be the corresponding forcing; then $|{\bf f}_{(n)}^{s_n}| \le C\delta(x_1)^{(2n-1)/2}$. For any fixed $m\ge 2$, choosing $s_n$ sufficiently large and arguing as in Step 2, we obtain
\[
 |\nabla^m ({\bf w}_{(n)}- {\bf w}_{(n)}^{s_n})|+ |\nabla^{m-1}(q_{(n)}-q_{(n)}^{s_n})|\le C.
\]
Since ${\bf v}^{\#},{\bf v}_{(1)}^{s_1},\ldots,{\bf v}_{(n)}^{s_n}$ all satisfy Condition S, Lemma~\ref{st2} implies that ${\bf f}_{(n)}^{s_n}$ satisfies Condition T. This closes the induction.

\medskip
\noindent\textbf{Step 4. Estimates for $({\bf v}_0,\check p_0)$.} Fix $m\ge 5$. For every $k\ge1$, \eqref{ys-step4} gives $|{\bf f}_{(k)}|\le C\delta(x_1)^{(2k-1)/2}$, and Proposition \ref{keyprop2} applied to $({\bf w}_{(k)},q_{(k)})$ yields
\begin{equation}\label{est-fina}
|\nabla^m {\bf w}_{(k)}|+|\nabla^{m-1}q_{(k)}|\le
C\delta(x_1)^{\frac{2k+3}{2}-m}.
\end{equation}
Choose $k$ sufficiently large, depending on $m$. By the recursive definitions of Step 3,
\[
{\bf v}_0={\bf w}_{(k+1)}+
\sum\limits_{i=1}^k\big({\bf w}_{(i)}-{\bf w}_{(i)}^{s_i}\big)+
\sum\limits_{i=1}^{k+1}{\bf v}_{(i)},\qquad \check p_0=q_{(k+1)}+\sum\limits_{i=1}^k\big(q_{(i)}-q_{(i)}^{s_i}\big)+
\sum\limits_{i=1}^{k+1}p_{(i)}.
\]
Therefore, by \eqref{est-vn-sint} and \eqref{est-fina},
\[
|\nabla^m {\bf v}_0|\le|\nabla^m {\bf w}_{(k+1)}|+
\sum\limits_{i=1}^k|\nabla^m {\bf w}_{(i)}-\nabla^m {\bf w}_{(i)}^{s_i}|+\sum\limits_{i=1}^{k+1}|\nabla^m {\bf v}_{(i)}|\le
C\delta(x_1)^{-\frac{m+1}{2}},
\]
and the same computation for the pressure gives
\begin{equation}\label{est-vopo}
|\nabla^m {\bf v}_0|+|\nabla^{m-1}\check p_0|\le C\delta(x_1)^{-\frac{m+1}{2}},\quad m\ge5.
\end{equation}

\medskip
\noindent\textbf{Step 5. Estimates for $({\bf u}_0,p_0)$.}
Set
\[
{\bf W}_0={\bf u}_0-{\bf v}_0,
\qquad
Q_0=p_0-\check p_0.
\]
Subtracting \eqref{equ_v00} from \eqref{equ_v32D}, we find that $({\bf W}_0,Q_0)$ solves
\begin{equation}\nonumber
\begin{cases}
\begin{aligned}
\mu\Delta {\bf W}_0
&=
\nabla Q_0
+{\bf W}_0\cdot\nabla {\bf W}_0
+({\bf v}_0+{\bf u}^{\#})\cdot\nabla {\bf W}_0
+{\bf W}_0\cdot(\nabla {\bf v}_0+\nabla {\bf u}^{\#})\\
&\quad
+{\bf v}_0\cdot(\nabla {\bf u}^{\#}-\nabla {\bf v}^{\#})
+({\bf u}^{\#}-{\bf v}^{\#})\cdot\nabla {\bf v}_0
+{\bf u}^{\#}\cdot\nabla {\bf u}^{\#}
-{\bf v}^{\#}\cdot\nabla {\bf v}^{\#},
&\quad&\text{in }\Omega_{2R},\\
\nabla\cdot {\bf W}_0&=0, &&\text{in }\Omega_{2R},\\
{\bf W}_0&=0, &&\text{on }\Gamma_{2R}^{\pm}.
\end{aligned}
\end{cases}
\end{equation}
Choosing $s$ sufficiently large, Propositions \ref{propub} and \ref{proui} give
\[|{\bf v}_0\cdot(\nabla {\bf u}^{\#}-\nabla {\bf v}^{\#})+({\bf u}^{\#}-{\bf v}^{\#})\cdot\nabla {\bf v}_0+{\bf u}^{\#}\cdot\nabla {\bf u}^{\#}-{\bf v}^{\#}\cdot\nabla {\bf v}^{\#}|\le C\delta(x_1)^{m-2},\]
and Proposition \ref{keyprop2} then yields
\[
|\nabla^m {\bf W}_0|+|\nabla^{m-1}Q_0|\le C.
\]
Combining this with \eqref{est-vopo} gives
\[
|\nabla^m {\bf u}_0|+|\nabla^{m-1}p_0|\le
C\delta(x_1)^{-\frac{m+1}{2}},\quad m\ge5.
\]
Together with \eqref{esti-hio-step1}, this completes the proof of Theorem \ref{u0}.
\end{proof}

\section{Upper and lower bounds}\label{sec:5}

This section completes the proofs of the main results. The upper bounds follow by assembling the estimates of Sections \ref{sec:2}--\ref{sec:4}: summing the bounds for the Stokes profiles, the regular part ${\bf u}_b$, and the nonlinear remainder $({\bf u}_0,p_0)$, together with the coefficient bounds of Lemma \ref{c1-c2}, yields Theorem \ref{thm:upper}. The lower bounds require additional structure: under the symmetry assumption $({\rm S_H})$ and for boundary data $\lambda\boldsymbol{\varphi}$ with sufficiently small amplitude $\lambda>0$, we compare the Navier--Stokes solution with the corresponding Stokes flow, whose singular lower bounds are known from \cite{DLTZ3}. Proposition \ref{prop:qstokes-com} shows that, after normalization by $\lambda$, the difference between the two solutions is of order $\lambda$ at the singular scale---equivalently, the nonlinear correction to the Stokes profile is quadratic in the amplitude; the proof combines the coercivity of the resistance matrix with the comparison scheme of Section \ref{sec:4}, with the factor $\lambda$ tracked throughout. Choosing $\lambda$ small, independently of $\varepsilon$, the correction is absorbed into the linear leading term, which yields Theorem \ref{thm:lower}.

\subsection{Upper bounds}

\begin{proof}[Proof of Theorem \ref{thm:upper}]
Let $x\in\Omega_R$. By the decomposition \eqref{nablau_dec}, Propositions \ref{propub} and \ref{proui}, Lemma \ref{c1-c2}, and Theorem \ref{u0},
\[
|\nabla{\bf u}(x)|\le\sum\limits_{\alpha=1}^{3}|C_{1}^{\alpha}-C_{2}^{\alpha}|\,|\nabla{\bf u}_{1}^{\alpha}(x)|+|\nabla{\bf u}_{b}(x)|+|\nabla{\bf u}_{0}(x)| \le C\delta(x_1)^{-\frac12}.
\]
For $m\ge2$, the same decomposition gives
\[
|\nabla^m{\bf u}(x)|\le\sum\limits_{\alpha=1}^{3}|C_{1}^{\alpha}-C_{2}^{\alpha}|\,|\nabla^{m}{\bf u}_{1}^{\alpha}(x)|+|\nabla^{m}{\bf u}_{b}(x)|+|\nabla^{m}{\bf u}_{0}(x)| \le C\delta(x_1)^{-\frac{m+1}{2}},
\]
and
\[
|\nabla^{m-1}p(x)|\le\sum\limits_{\alpha=1}^{3}|C_{1}^{\alpha}-C_{2}^{\alpha}|\,|\nabla^{m-1}p_1^{\alpha}(x)|+|\nabla^{m-1}p_b(x)|+|\nabla^{m-1}p_0(x)| \le C\delta(x_1)^{-\frac{m+1}{2}}.
\]
For the pressure itself,
\begin{align*}
|p(x)-p(z_1,0)|&\le\sum\limits_{\alpha=1}^{3}|C_1^{\alpha}-C_2^{\alpha}|\,|p_1^{\alpha}(x)-p_1^{\alpha}(z_1,0)|+|p_b(x)-p_b(z_1,0)|+|p_0(x)-p_0(z_1,0)|\\
&\le C\delta(x_1)^{-\frac32}.   
\end{align*}
Since $C^{-1}(\varepsilon+|x_1|^2)\le\delta(x_1)\le C(\varepsilon+|x_1|^2)$, the asserted estimates follow.
\end{proof}

\subsection{Lower bounds}

The lower bounds are obtained by comparing the Navier--Stokes solution with the corresponding Stokes flow. Following \cite{DLTZ3}, we impose the symmetry assumption
\begin{equation*}
({\rm S_H}):
\begin{cases}
D \ \text{and}\ D_1\cup D_2 \ \text{are symmetric with respect to the } x_2\text{-axis},\\
D_1\cup D_2 \ \text{is asymmetric with respect to the line } \{x_2=0\},
\end{cases}
\end{equation*}
and assume that, near the origin, the boundary profiles are quadratic:
\begin{equation}\label{jtxs}
h_1(x_1)=\kappa_1|x_1|^2,\quad h_2(x_1)=\kappa_2|x_1|^2,
\end{equation}
where $\kappa_1,\kappa_2>0$ and $\kappa_1\neq\kappa_2$. The condition $\kappa_1\neq\kappa_2$ encodes the asymmetry of the two inclusions across the line $\{x_2=0\}$. For $\lambda>0$, consider the Navier--Stokes system
\begin{equation}\label{NS-lambda}
\begin{cases}
\mu\Delta{\bf u}^{\lambda}=\nabla p^\lambda+{\bf u}^{\lambda}\cdot\nabla{\bf u}^{\lambda},\quad \nabla\cdot{\bf u}^{\lambda}=0&\text{in }\Omega,\\
{\bf u}^{\lambda}=\sum\limits_{\alpha=1}^3C_{i,\lambda}^{\alpha}\boldsymbol{\psi}_\alpha & \text{on }\partial D_i,\quad i=1,2,\\
{\bf u}^{\lambda}=\lambda\boldsymbol{\varphi}&\text{on }\partial D,\\
\int_{\partial D_i}\boldsymbol{\psi}_\beta\cdot\sigma[{\bf u}^{\lambda},p^\lambda]\nu=0, & i=1,2,\quad \beta=1,2,3.
\end{cases}
\end{equation}

\begin{theorem}[Lower bounds]\label{thm:lower}
Assume the hypotheses of Theorem \ref{thm:upper}, $({\rm S_{H}})$, and \eqref{jtxs} with $\kappa_1\neq\kappa_2$. Let ${\bf u}^{\lambda} \in H^{1}(D; \mathbb{R}^2)\cap C^{m+1}(\bar{\Omega}; \mathbb{R}^2)$ and $p^{\lambda} \in L^2(D)\cap C^{m}(\bar{\Omega})$ solve \eqref{NS-lambda}. Then there exists $\lambda_0>0$ such that, for every fixed $0<\lambda\le\lambda_0$, every $m\ge1$, and all sufficiently small $\varepsilon>0$, there are constants $r_m>0$ and $c>0$ independent of $\varepsilon$ such that
\begin{equation*}
\big|\partial_{x_2}({\bf u}^{\lambda})^{(1)}(r_m\sqrt{\varepsilon},0)\big|\ge c\varepsilon^{-\frac{1}{2}}
\quad\text{and}\quad
\big|\partial_{x_1}^{m-1}\partial_{x_2}^2({\bf u}^{\lambda})^{(1)}(r_m\sqrt{\varepsilon},0)\big|\ge c\varepsilon^{-\frac{m+2}{2}}.
\end{equation*}
\end{theorem}

Let $({\bf U},P)$ solve the Stokes problem
\begin{equation}\label{full-stokes-comparison}
\begin{cases}
\mu\Delta {\bf U}=\nabla P, \quad \nabla\cdot{\bf U}=0 & \text{in }\Omega,\\
{\bf U}=\sum\limits_{\alpha=1}^{3}\overline C_i^\alpha\boldsymbol{\psi}_\alpha & \text{on }\partial D_i,\quad i=1,2,\\
{\bf U}=\boldsymbol{\varphi} & \text{on }\partial D,\\
\int_{\partial D_i}\boldsymbol{\psi}_\beta\cdot\sigma[{\bf U},P]\nu=0, & i=1,2,\quad \beta=1,2,3,
\end{cases}
\end{equation}
where the constants $\overline C_i^\alpha$ are determined by the force and torque balance. By \cite[Theorem 1.1]{DLTZ3}, under the assumptions of Theorem \ref{thm:lower}, for every fixed $m\ge1$ there exist $r_m>0$ and $c>0$, independent of $\varepsilon$, such that, with $x_\varepsilon:=(r_m\sqrt{\varepsilon},0)$,
\begin{equation}\label{stokes-lower-new}
\big|\partial_{x_2} {\bf U}^{(1)}(x_\varepsilon)\big|\ge c\varepsilon^{-\frac12},\quad \big|\partial_{x_1}^{\,m-1}\partial_{x_2}^2 {\bf U}^{(1)}(x_\varepsilon)\big|\ge c\varepsilon^{-\frac{m+2}{2}}.
\end{equation}
The proof of Theorem \ref{thm:lower} thus reduces to showing that the Navier--Stokes solution with small boundary amplitude is a quadratic perturbation of the Stokes solution at the singular scale.

\begin{prop}\label{prop:qstokes-com}
Fix $m\ge1$. Let $({\bf u}^{\lambda},p^\lambda)$ solve \eqref{NS-lambda} with $0<\lambda\le\lambda_0$, where $\lambda_0>0$ is sufficiently small. Then
\begin{equation}\label{quac-com}
\big|\partial_{x_2}\big(({\bf u}^{\lambda})^{(1)}-\lambda {\bf U}^{(1)}\big)(x_\varepsilon)\big|\le C\lambda^2\varepsilon^{-\frac{1}{2}},\quad \big|\partial_{x_1}^{\,m-1}\partial_{x_2}^2\big(({\bf u}^{\lambda})^{(1)}-\lambda {\bf U}^{(1)}\big)(x_\varepsilon)\big|\le C\lambda^2\varepsilon^{-\frac{m+2}{2}},
\end{equation}
with $C$ independent of $\lambda$ and $\varepsilon$.
\end{prop}

\begin{proof}
The proof is divided into four steps.

\medskip
\noindent
{\bf Step 1. Normalization.}
Set $\widehat{\bf u}^{\lambda}:=\lambda^{-1}{\bf u}^{\lambda}$, $\widehat p^\lambda:=\lambda^{-1}p^\lambda$, and $\widehat C_{i,\lambda}^{\alpha}:=\lambda^{-1}C_{i,\lambda}^{\alpha}$. Then
\begin{equation}\label{normalized-NS}
\mu\Delta\widehat{\bf u}^{\lambda}=\nabla\widehat p^\lambda+\lambda\widehat{\bf u}^{\lambda}\cdot\nabla\widehat{\bf u}^{\lambda},\quad \nabla\cdot\widehat{\bf u}^{\lambda}=0\quad\text{in }\Omega,
\end{equation}
with boundary value $\boldsymbol{\varphi}$ on $\partial D$. Define
\[
{\bf V}^{\lambda}:=\widehat{\bf u}^{\lambda}-{\bf U},\quad Q^\lambda:=\widehat p^\lambda-P,\quad d_{i,\lambda}^{\alpha}:=\widehat C_{i,\lambda}^{\alpha}-\overline C_i^\alpha.
\]
Subtracting \eqref{full-stokes-comparison} from \eqref{normalized-NS} gives
\begin{equation}\nn
\begin{cases}
\mu\Delta{\bf V}^{\lambda}=\nabla Q^\lambda+{\bf f}^{\lambda},\quad \nabla\cdot{\bf V}^{\lambda}=0&\text{in }\Omega,\\
{\bf V}^{\lambda}=\sum\limits_{\alpha=1}^3d_{i,\lambda}^{\alpha}\boldsymbol{\psi}_\alpha & \text{on }\partial D_i,\quad i=1,2,\\
{\bf V}^{\lambda}=0&\text{on }\partial D,
\end{cases}
\end{equation}
where ${\bf f}^{\lambda}:=\lambda\widehat{\bf u}^{\lambda}\cdot\nabla\widehat{\bf u}^{\lambda}$. Both $({\bf U},P)$ and $(\widehat{\bf u}^{\lambda},\widehat p^\lambda)$ satisfy the force and torque balance, so
\[
\int_{\partial D_i}\boldsymbol{\psi}_\beta\cdot \sigma[{\bf V}^{\lambda},Q^\lambda]\nu=0,\quad i=1,2,\quad \beta=1,2,3.
\]
Decompose
\begin{equation}\label{V-decomposition}
{\bf V}^{\lambda} =\sum\limits_{i=1}^2\sum\limits_{\alpha=1}^3d_{i,\lambda}^{\alpha}{\bf u}_i^\alpha+{\bf z}^{\lambda},\quad Q^\lambda=\sum\limits_{i=1}^2\sum\limits_{\alpha=1}^3d_{i,\lambda}^{\alpha}p_i^\alpha+\pi^\lambda,
\end{equation}
where $({\bf z}^{\lambda},\pi^\lambda)$ solves
\begin{equation}\nn
\begin{cases}
\mu\Delta{\bf z}^{\lambda}=\nabla\pi^\lambda+{\bf f}^{\lambda}&\text{in }\Omega,\\
\nabla\cdot{\bf z}^{\lambda}=0 &\text{in }\Omega,\\
{\bf z}^{\lambda}=0&\text{on }\partial D_1\cup\partial D_2\cup\partial D.
\end{cases}
\end{equation}
The estimates of Sections \ref{sec:2} and \ref{sec:3} are uniform for $0\le\lambda\le\lambda_0$, the only change in \eqref{normalized-NS} being the factor $\lambda$ in front of the quadratic term. Repeating the proof of the upper bounds yields
\[
|\widehat{\bf u}^{\lambda}(x)|\le C,\quad |\nabla\widehat{\bf u}^{\lambda}(x)|\le C\delta(x_1)^{-1/2},\quad x\in\Omega_R,
\]
with $C$ independent of $\lambda$ and $\varepsilon$, and consequently
\begin{equation}\label{f-lambda-basic}
|{\bf f}^{\lambda}(x)|\le C\lambda\delta(x_1)^{-1/2},\quad x\in\Omega_R.
\end{equation}

\medskip
\noindent
{\bf Step 2. Coefficient bounds.} Set
\[
b_{j,\lambda}^{\beta}:=\int_{\partial D_j}\boldsymbol{\psi}_\beta\cdot\sigma[{\bf z}^{\lambda},\pi^\lambda]\nu,\quad j=1,2,\quad \beta=1,2,3.
\]
Since ${\bf z}^{\lambda}=0$ on the whole boundary and $({\bf u}_j^\beta,p_j^\beta)$ solves the homogeneous Stokes system, the reciprocal identity gives
\[
b_{j,\lambda}^{\beta}=-\int_{\Omega}{\bf f}^{\lambda}\cdot{\bf u}_j^\beta\,dx.
\]
By Proposition \ref{proui} and \eqref{f-lambda-basic}, $|{\bf u}_j^\beta|\le C$ for $\beta=1,3$ and $|{\bf u}_j^2|\le C\delta(x_1)^{-1/2}$ in the neck. Since the vertical thickness of the neck is $\delta(x_1)$,
\[
\int_{\Omega_R}\delta(x_1)^{-1/2}|{\bf u}_j^\beta|\,dx\le C,\quad \beta=1,3,\qquad \int_{\Omega_R}\delta(x_1)^{-1/2}|{\bf u}_j^2|\,dx\le C\int_{-R}^{R}\,dx_1\le C,
\]
while the contribution from $\Omega\setminus\Omega_R$ is bounded by standard regularity. Hence
\begin{equation}\nn
|b_{j,\lambda}^{\beta}|\le C\lambda,\quad j=1,2,\quad \beta=1,2,3.
\end{equation}

To bound $d_{i,\lambda}^{\alpha}$ we use the coercivity of the resistance matrix. For ${\bf d}=(d_1^1,d_1^2,d_1^3,d_2^1,d_2^2,d_2^3)^\mathrm{T}$, set
\[
{\bf U}_{\bf d}:=\sum\limits_{i=1}^2\sum\limits_{\alpha=1}^3d_i^\alpha {\bf u}_i^\alpha,
\qquad
(A{\bf d})_{(j,\beta)}:=\sum\limits_{i=1}^2\sum\limits_{\alpha=1}^3a_{ij}^{\alpha\beta}d_i^\alpha.
\]
Then
\[
{\bf d}^\mathrm{T} A{\bf d}=2\mu\int_\Omega|e({\bf U}_{\bf d})|^2\,dx,
\]
and the six equilibrium equations read $A{\bf d}_\lambda={\bf b}_\lambda$. Extend ${\bf U}_{\bf d}$ to $D$ by $\widetilde{\bf U}_{\bf d}=\sum\limits_{\alpha=1}^3d_i^\alpha\boldsymbol{\psi}_\alpha$ in $D_i$, $i=1,2$. The traces agree on $\partial D_i$ and ${\bf U}_{\bf d}=0$ on $\partial D$, so $\widetilde{\bf U}_{\bf d}\in H_0^1(D;\mathbb R^2)$; moreover, $e(\widetilde{\bf U}_{\bf d})=0$ in $D_1\cup D_2$, whence
\[
\|e(\widetilde{\bf U}_{\bf d})\|_{L^2(D)}=\|e({\bf U}_{\bf d})\|_{L^2(\Omega)}.
\]
The Korn inequality on the fixed domain $D$ gives
\[
\|\widetilde{\bf U}_{\bf d}\|_{H^1(D)}\le C\|e({\bf U}_{\bf d})\|_{L^2(\Omega)},
\]
with $C$ independent of $\varepsilon$. Since $\{\boldsymbol{\psi}_1,\boldsymbol{\psi}_2,\boldsymbol{\psi}_3\}$ is a basis of the rigid displacements,
\[
|{\bf d}|^2\le C\sum\limits_{i=1}^2\Big\|\sum\limits_{\alpha=1}^3d_i^\alpha\boldsymbol{\psi}_\alpha\Big\|_{H^1(D_i)}^2\le C\|\widetilde{\bf U}_{\bf d}\|_{H^1(D)}^2.
\]
Consequently, ${\bf d}^\mathrm{T} A{\bf d}\ge c|{\bf d}|^2$ with $c>0$ independent of $\varepsilon$. For ${\bf d}={\bf d}_\lambda$,
\[
c|{\bf d}_\lambda|^2\le{\bf b}_\lambda\cdot{\bf d}_\lambda\le|{\bf b}_\lambda|\,|{\bf d}_\lambda|\le C\lambda|{\bf d}_\lambda|,
\]
so
\begin{equation}\nn
|d_{i,\lambda}^{\alpha}|\le C\lambda,\quad i=1,2,\quad \alpha=1,2,3.
\end{equation}
The Cramer-rule argument of Lemma \ref{c1-c2}, with the right-hand side multiplied by $\lambda$, then gives
\begin{equation}\nn
|d_{1,\lambda}^{1}-d_{2,\lambda}^{1}|,\,\,|d_{1,\lambda}^{3}-d_{2,\lambda}^{3}|\le C\lambda\sqrt{\varepsilon},\quad |d_{1,\lambda}^{2}-d_{2,\lambda}^{2}|\le C\lambda\varepsilon^{3/2}.
\end{equation}

\medskip
\noindent
{\bf Step 3. Derivative estimates for the zero-boundary correction.} We claim that
\begin{equation}\label{z-mixed}
\Big|\partial_{x_2}({\bf z}^\lambda)^{(1)}(x_\varepsilon)\Big|\le C\lambda\varepsilon^{-\frac12},\quad \Big|\partial_{x_1}^{\,m-1}\partial_{x_2}^2({\bf z}^\lambda)^{(1)}(x_\varepsilon)\Big|\le C\lambda\varepsilon^{-\frac{m+2}{2}}.
\end{equation}
Indeed, ${\bf z}^\lambda$ solves a Stokes problem whose forcing ${\bf f}^\lambda$ is given explicitly by $\widehat{\bf u}^\lambda$, so the comparison scheme of Steps 2--4 in the proof of Theorem~\ref{u0} applies directly, with every forcing term carrying the additional factor $\lambda$: the polynomial approximations of $\widehat{\bf u}^{\lambda}$ satisfy Condition~S, Lemma~\ref{st2} then shows that the quadratic forcing terms satisfy Condition~T, and Corollary~\ref{st101} yields polynomial Stokes corrections satisfying Condition~S, while the successive remainders gain positive powers of $\delta(x_1)$. At $x_2=0$, the definition of $P_l^\beta$ together with Condition~T gives
\[
\Big|\partial_{x_2}({\bf z}^\lambda)^{(1)}(x_1,0)\Big|\le C\lambda\delta(x_1)^{-\frac12},\quad \Big|\partial_{x_1}^{\,m-1}\partial_{x_2}^2({\bf z}^\lambda)^{(1)}(x_1,0)\Big|\le C\lambda\delta(x_1)^{-\frac{m+2}{2}}.
\]
The remaining details are identical to those in the proof of Theorem~\ref{u0}.

\medskip
\noindent
{\bf Step 4. Completion of the comparison.} Rewrite the linear part of \eqref{V-decomposition} as
\begin{equation}\nn
{\bf V}^{\lambda}=\sum\limits_{\alpha=1}^3(d_{1,\lambda}^{\alpha}-d_{2,\lambda}^{\alpha}){\bf u}_1^\alpha+\sum\limits_{\alpha=1}^3d_{2,\lambda}^{\alpha}({\bf u}_1^\alpha+{\bf u}_2^\alpha)+{\bf z}^{\lambda}.
\end{equation}
By the estimates for $\nabla {\bf u}_i^\alpha$ in \cite[Propositions 3.1, 4.1, and 5.1]{DLTZ1} and \eqref{z-mixed},
\begin{equation}\label{V-final}
\Big|\partial_{x_2}({\bf V}^\lambda)^{(1)}(x_\varepsilon)\Big|\le C\lambda\varepsilon^{-\frac{1}{2}},\quad\Big|\partial_{x_1}^{\,m-1}\partial_{x_2}^2({\bf V}^\lambda)^{(1)}(x_\varepsilon)\Big|\le C\lambda\varepsilon^{-\frac{m+2}{2}}.
\end{equation}
Since ${\bf u}^{\lambda}-\lambda{\bf U}=\lambda{\bf V}^{\lambda}$, \eqref{V-final} gives \eqref{quac-com}.
\end{proof}

\begin{proof}[Proof of Theorem \ref{thm:lower}]
By \eqref{stokes-lower-new} and Proposition \ref{prop:qstokes-com},
\begin{align*}
\Big|\partial_{x_1}^{\,m-1}\partial_{x_2}^2({\bf u}^{\lambda})^{(1)}(x_\varepsilon)\Big|
\ge\lambda\big(c-C\lambda\big)\varepsilon^{-\frac{m+2}{2}}.
\end{align*}
Choose $\lambda>0$, independently of $\varepsilon$, so small that $C\lambda\le\frac{c}{2}$. Then, for all sufficiently small $\varepsilon>0$,
\[
\Big|\partial_{x_1}^{m-1}\partial_{x_2}^2({\bf u}^{\lambda})^{(1)}(r_m\sqrt{\varepsilon},0)\Big|\ge\frac{c\lambda}{2}\,\varepsilon^{-\frac{m+2}{2}},
\]
and similarly
\[
\Big|\partial_{x_2}({\bf u}^{\lambda})^{(1)}(r_m\sqrt{\varepsilon},0)\Big|\ge\frac{c\lambda}{2}\,\varepsilon^{-\frac{1}{2}}.
\]
Since $\lambda$ is now fixed, $c\lambda/2$ is a positive constant independent of $\varepsilon$; renaming it gives the asserted bounds.
\end{proof}

\bigskip
\noindent{\bf Acknowledgments.} H. Li was partially supported by the National Natural Science Foundation of China (Grant No.~12471191), the Beijing Natural Science Foundation (Grant No.~1242006), and the Fundamental Research Funds for the Central Universities (Grant No.~2233200015). P. Zhang was partially supported by the Postdoctoral Fellowship Program of CPSF (Grant No.~GZB20260750), the China Postdoctoral Science Foundation (Grant No.~2025M783092) and the Open Project Program of the Key Laboratory of Mathematics and Complex Systems, Beijing Normal University (Grant No.~K202601).

\section*{Declarations}

\noindent{\bf Data availability.} This is a theoretical research, and no data was used or generated. 

\noindent{\bf Conflict of interest.} The authors declare that they have no conflict of interest.


\begin{thebibliography}{99}
		
\bibitem{AKKY} 
H. Ammari; H. Kang; D. Kim; S. Yu, Quantitative estimates for stress concentration of the Stokes flow between adjacent circular cylinders, SIAM J. Math. Anal. 55 (2023), no. 4, 3755-3806. 

\bibitem{AKL3} 
H. Ammari; H. Kang; H. Lee; J. Lee; M. Lim, Optimal estimates for the electrical field in two dimensions, J. Math. Pures Appl. 88 (2007) 307-324.

\bibitem{AKL} 
H. Ammari; H. Kang; M. Lim, Gradient estimates for solutions to the conductivity problem, Math. Ann. 332 (2005), 277-286.

\bibitem{BLY} 
E. Bao; Y.Y. Li; B. Yin, Gradient estimates for the perfect conductivity problem, Arch. Ration. Mech. Anal. 193 (2009), 195--226.

\bibitem{Bab} 
I. Babu\u{s}ka; B. Andersson; P. Smith; K. Levin, Damage analysis of fiber composites. I. Statistical analysis on fiber scale, Comput. Methods Appl. Mech. Engrg. 172 (1999), 27-77.
		
\bibitem{BLL}  
J.G. Bao; H.G. Li; Y.Y. Li, Gradient estimates for solutions of the Lam\'{e} system with partially infinite coefficients, Arch. Ration. Mech. Anal. 215 (2015), 307-351.
		
\bibitem{BLL2} 
J.G. Bao; H.G. Li; Y.Y. Li, Gradient estimates for solutions of the Lam\'e system with partially infinite coefficients in dimensions greater than two, Adv. Math. 305 (2017), 298-338.

\bibitem{BGN}
L. Berlyand; Y. Gorb; A. Novikov, Fictitious fluid approach and anomalous blow-up of the dissipation rate in a two-dimensional model of concentrated suspensions, Arch. Ration. Mech. Anal., 193 (2009), 585-622.

\bibitem{BP}
L. Berlyand; A. Panchenko, Strong and weak blow-up of the viscous dissipation rates for concentrated suspensions, J. Fluid Mech., 578 (2007), 1-34.

\bibitem{BV}
E. Bonnetier; M. Vogelius, An elliptic regularity result for a composite medium with ``touching" fibers of circular cross-section, SIAM J. Math. Anal. 31 (2000), no. 3, 651-677.

\bibitem{BT1} 
E. Bonnetier; F. Triki, Pointwise bounds on the gradient and the spectrum of the Neumann--Poincar\'e operator: the case of 2 discs,
in Multi-scale and High-Contrast PDE: From Modelling, to Mathematical Analysis, to Inversion, Contemp. Math. 577, Amer. Math. Soc. Providence, RI, 2012, pp. 81-91.


\bibitem{CL21} 
Y. Chen; H.G. Li, Estimates and asymptotics for the stress concentration between closely spaced stiff $C^{1,\gamma}$ inclusions in linear elasticity, J. Funct. Anal. 281 (2021), no. 2, Paper No. 109038, 63 pp.
        
\bibitem{DLTZ} 
H.J. Dong; H.G. Li; H.J. Teng; P.H. Zhang, Optimal higher derivative estimates for solutions of the Lam\'e system with closely spaced hard inclusions, Math. Ann. 393 (2025), no. 3-4, 3561–3607.

\bibitem{DLTZ1}
H.J. Dong; H.G. Li; H.J. Teng; P.H. Zhang, Optimal higher derivative estimates for Stokes equations with closely spaced rigid inclusions, Arch. Ration. Mech. Anal. 249 (2025), no. 6, Paper No. 71.

\bibitem{DLTZ2}
H.J. Dong; H.G. Li; H.J. Teng; P.H. Zhang, Higher derivative estimates for Stokes equations with closely spaced rigid inclusions in three dimensions. arXiv:2512.00866. Preprint (2025).

\bibitem{DLTZ3}
H.J. Dong; H.G. Li; H.J. Teng; P.H. Zhang, Sharp lower bounds for higher derivatives of the Stokes equations with closely spaced rigid inclusions. Submitted.

\bibitem{DLY1} 
H.J. Dong; Y.Y. Li; Z.L. Yang, Optimal gradient estimates of solutions to the insulated conductivity problem in dimension greater than two, J. Eur. Math. Soc. 27 (2025), no. 8, 3275-3296. 
		
\bibitem{GaldiBook}
G.P. Galdi, An introduction to the mathematical theory of the Navier--Stokes equations: steady-state problems, Springer, Cham (2011).

\bibitem{GS15}
O. Glass; F. Sueur, Uniqueness results for weak solutions of two-dimensional fluid-solid systems, Arch. Ration. Mech. Anal. 218 (2015), no. 2, 907--944.

\bibitem{HLLZ}
X. Hao; H.G. Li; P.F. Li; P.H. Zhang, Optimal gradient blowup for the Stokes system between close-to-touching $C^{1,\gamma}$ inclusions. Submitted.
     
\bibitem{Jeffery}
G.B. Jeffery, The motion of ellipsoidal particles immersed in a viscous fluid, Proc. Roy. Soc. London Ser. A, 102 (1922), 161-179.

\bibitem{KY} 
H. Kang; S. Yu, Quantitative characterization of stress concentration in the presence of closely spaced hard inclusions in two-dimensional linear elasticity, Arch. Ration. Mech. Anal. 232 (2019) 121-196.

\bibitem{Keller}
J.B. Keller, Conductivity of a medium containing a dense array of perfectly conducting spheres or cylinders or nonconducting cylinders, J. Appl. Phys. 34 (1963), 991-993.
		
\bibitem{Kirchhoff}
G. Kirchhoff, \"Uber die Bewegung eines Rotationsk\"orpers in einer Fl\"ussigkeit, J. Reine Angew. Math. 71 (1869), 237-281.
        
\bibitem{Lady} 
O.A. Ladyzhenskaya, The mathematical theory of viscous 
incompressible flow, Mathematics and its applications, vol 2, 2nd edn. Gordon and Breach, New York (1969).

\bibitem{LLLZ} B.Y. Li; H.G. Li; Y.L. Li; P.H. Zhang, High-order finite element method for perfect conductivity and linear elasticity with nearly touching inclusions. arXiv:2607.22128(2026). To appear in SIAM J. Numer. Anal.
    
\bibitem{LX1}  
H.G. Li; L.J. Xu, Estimates for stress concentration between two adjacent rigid inclusions in two-dimensional Stokes flow, Sci. China Math. 64 (2024), 1-38. 
		
\bibitem{LX2}  
H.G. Li; L.J. Xu, Estimates for stress concentration between two adjacent rigid inclusions in Stokes flow, J. Funct. Anal. 286 (2024), no. 6, Paper No. 110313, 53 pp.


\bibitem{LiBaoYin}
H. G. Li; Y. Y. Li; E. Bao; B. Yin, Derivative estimates of solutions of elliptic systems in narrow regions, Quart. Appl. Math. 72 (2014), 589--596.

\bibitem{LZZ} 
H.G. Li; J.H. Zhang; P.H. Zhang, Characterization of the stress concentration between two adjacent rigid particles in Stokes flow, Calc. Var. Partial Differential Equations 64 (2025), no. 3, Paper No. 103, 33 pp. 

\bibitem{LZ}
H.G. Li; P.H. Zhang, Stress concentration between two adjacent rigid particles in Navier--Stokes flow, SIAM J. Math. Anal.  57 (2025), no.~5, 4756--4794.

\bibitem{LN}  
Y.Y. Li; L. Nirenberg. Estimates for elliptic system from composite material, Comm. Pure Appl. Math. 56 (2003), 892-925.

\bibitem{LV} 
Y.Y. Li; M. Vogelius, Gradient estimates for solutions to 
divergence form elliptic equations with discontinuous coefficients, Arch. Ration. Mech. Anal. 153 (2000), 91-151.

\bibitem{LiYang} 
Y.Y. Li; Z.L. Yang, Gradient estimates of solutions to the insulated conductivity problem in dimension greater than two, Math. Ann. 385 (2023), no. 3-4, 1775-1796.

\bibitem{Reynolds}
O. Reynolds, On the theory of lubrication and its application to Tower's experiments, Phil. Trans. R. Soc. Lond. 177 (1886), 157-234.

\bibitem{Stokes} 
G. Stokes, On the effect of internal friction of fluids on the motion of pendulums, Trans. Cambridge Philos. Soc. 9 (1851), 8-85.

\bibitem{Ben}
B. Weinkove, The insulated conductivity problem, effective gradient estimates and the maximum principle, Math. Ann. 385 (2023), no. 1-2, 1-16.
		
\end{thebibliography}
\end{document}